\documentclass[a4paper,11pt,twoside]{article}
\usepackage[margin=27mm,top=24mm,bottom=24mm,headheight=15pt,headsep=8mm,footskip=12mm]{geometry}
\usepackage[T1]{fontenc}
\usepackage{lmodern,amsmath,amssymb,amsthm,microtype,xcolor,fancyhdr,mathtools,enumitem,booktabs}
\definecolor{ink}{HTML}{173D52}
\definecolor{sea}{HTML}{086759}
\usepackage[colorlinks,linkcolor=sea,urlcolor=sea,citecolor=sea,
  pdftitle={Dimension and irrationality in Chowla--Milnor spaces}]{hyperref}
\hypersetup{bookmarksdepth=2,bookmarksnumbered=true}
\setlist{topsep=4pt,itemsep=2pt,parsep=0pt}
\allowdisplaybreaks[1]
\numberwithin{equation}{section}
\newtheorem{theorem}{Theorem}
\newtheorem{lemma}{Lemma}[section]
\newtheorem{proposition}[lemma]{Proposition}
\newtheorem{corollary}[lemma]{Corollary}
\newtheorem{apptheorem}[lemma]{Theorem}
\theoremstyle{remark}
\newtheorem{remark}[lemma]{Remark}
\newtheorem{inputthm}{External input}

\newcommand{\Q}{\mathbb Q}
\newcommand{\C}{\mathbb C}\newcommand{\Z}{\mathbb Z}
\newcommand{\R}{\mathbb R}
\DeclareMathOperator{\Span}{Span}
\renewcommand{\Re}{\operatorname{Re}}
\renewcommand{\Im}{\operatorname{Im}}
\newcommand{\ii}{\mathrm{i}}
\newcommand{\ee}{\mathrm{e}}
\newcommand{\xik}[2]{\xi_{k,#1}(#2)}
\newcommand{\xilist}[2]{\boldsymbol{\xi}_{k,#1}(#2)}
\newcommand{\ord}{\operatorname{ord}}
\newcommand{\lcm}{\operatorname{lcm}}
\newcommand{\calA}{\mathcal A}\newcommand{\calB}{\mathcal B}

\author{Jia Li}
\makeatletter
\hypersetup{pdfauthor={\@author}}
\begin{document}
\thispagestyle{plain}
\begin{center}
{\LARGE\bfseries\color{ink} Dimension and irrationality in\\[4pt]
Chowla--Milnor spaces\par}
\vspace{7pt}
{\large\@author\par}
\vspace{4pt}
{\small 28 December 2026}
\end{center}
\makeatother

\begin{abstract}
For integers $k\geqslant2,q\geqslant3$ we study the odd subspace $V_k^-(q)$
generated over $\Q$ by the values
$\zeta^-(k,a/q)=\zeta(k,a/q)-(-1)^k\zeta(k,1-a/q)$
for $1\leqslant a<q/2$ with $\gcd(a,q)=1$.
If $k\log q=o(q)$, we obtain a lower bound
$(c_*-o(1))\sqrt{u/(k\log u)}$ for the dimension modulo the
rationals, where $u=q$ for even $q$, $u=2q$ for odd $q$ and
$c_*>0.63994$. We also count values outside a fixed-dimensional
$\Q$-subspace of $\R$ containing $1$. In particular, more than $\varphi(q)/(20\log q)$
of these odd parts are irrational for all sufficiently large
$q$, uniformly for $2\leqslant k\leqslant\log\log q$.
The dimension estimate uses a difference equation for the rational
terms of a family of linear forms. The counting argument uses real
interpolation to control shifts in prescribed residue classes and
an independent set in a graph of forbidden sums.
In a separate appendix we deduce the full Chowla--Milnor conjecture
using the Dirichlet $L$-value theorem of arithmetic tensor geometry
as an external input.
\end{abstract}


\section{Introduction}\label{sec:intro}
For $0<x\leqslant1$ and $\Re(s)>1$ write
\[
 \zeta(s,x)\coloneqq\sum_{m=0}^{+\infty}\frac{1}{(m+x)^s},
 \qquad \zeta(s)\coloneqq\zeta(s,1).
\]
Let $k\geqslant2$ and $q\geqslant3$ be integers. The Chowla--Milnor
conjecture asserts that the $\varphi(q)$ numbers $\zeta(k,a/q)$
with $1\leqslant a<q$ and $\gcd(a,q)=1$ are linearly independent
over $\Q$. See Chowla and Chowla~\cite{CC}, Milnor~\cite{Milnor}
and Gun, Murty and Rath~\cite{GMR}.

We follow Lai and the author~\cite[Definition~1.3]{LL}. For $1\leqslant a<q$,
the even and odd parts of $\zeta(k,a/q)$ are respectively
\begin{equation}\label{eq:opposite}
 \begin{aligned}
 \zeta^+\left(k,\frac aq\right)
 &\coloneqq\zeta\left(k,\frac aq\right)
      +(-1)^k\zeta\left(k,1-\frac aq\right),\\
 \zeta^-\left(k,\frac aq\right)
 &\coloneqq\zeta\left(k,\frac aq\right)
      -(-1)^k\zeta\left(k,1-\frac aq\right).
 \end{aligned}
\end{equation}
For $0<x<1$ we use the same definitions with $x$ in place of $a/q$.
Throughout, $\subset$ allows equality. We represent each unit modulo
$q$ by an integer in $[1,q-1]$. The set
\[
 \mathcal I_q\coloneqq
 \left\{a\in\Z:1\leqslant a<q/2,\ \gcd(a,q)=1\right\}
\]
contains exactly one representative of each pair of opposite units,
so $|\mathcal I_q|=\varphi(q)/2$. The Chowla--Milnor space and its
even and odd subspaces are
\begin{align*}
 V_k(q)&\coloneqq\Span_\Q\left\{\zeta\left(k,\frac aq\right)
           \,\middle|\, a\in(\Z/q\Z)^\times\right\},\\
 V_k^\pm(q)&\coloneqq\Span_\Q\left\{\zeta^\pm\left(k,\frac aq\right)
           \,\middle|\, a\in\mathcal I_q\right\}.
\end{align*}
Pairing $a$ with $q-a$ gives $V_k(q)=V_k^+(q)+V_k^-(q)$.
The elementary proof of Lemma~\ref{app:cyclo}, independent of the
external input in the appendix, gives
\[
 V_k^+(q)\subset (2\pi\ii)^k\Q(\ee^{2\pi\ii/q}),\qquad
 \dim_\Q V_k^+(q)=\frac{\varphi(q)}2.
\]
We measure the dimension modulo $\Q$ and count irrational odd parts by
\[
 D_k(q)\coloneqq\dim_\Q(\Q+V_k^-(q))-1,\qquad
 N_k(q)\coloneqq\bigl|\{a\in\mathcal I_q:\zeta^-(k,a/q)\notin\Q\}\bigr|.
\]
Thus $\dim_\Q V_k^-(q)-1\leqslant D_k(q)\leqslant\dim_\Q V_k^-(q)$.
Working modulo $\Q$ lets us clear constant terms without making
any assumption about the presence of $1$ in the space.

Lai and the author~\cite[Theorem~1.5]{LL} obtained a lower bound
$(1/\log 2-o(1))\log q$ for $\dim_\Q V_k^-(q)$ at fixed weight.
The partial fraction expansion in that paper gives linear forms in shifted
Hurwitz tails. We vary the shifts and use a recurrence to separate
the rational column from the residue columns. A second argument
uses a square in the integral kernel to work on prescribed sumsets
of residues.

Put
\begin{equation}\label{eq:constants}
 \mu_0=1.261,\qquad
 \kappa=\frac4\pi\sum_{j=0}^\infty
 \frac{(-1)^j}{(2j+1)\cosh((2j+1)\mu_0)},\qquad
 c_*=\sqrt{\frac{\mu_0\kappa}{2}}.
\end{equation}
We have $c_*=0.63994744\ldots$ and $\sqrt2\,c_*=0.90502235\ldots$.
We use the natural logarithm on $(0,\infty)$ and its principal
branch on $\C\setminus(-\infty,0]$.

\begin{theorem}[Dimension]\label{thm:main}
Let $u=q$ when $q$ is even and $u=2q$ when $q$ is odd. As
$q\to+\infty$ through arbitrary integers, for $k\geqslant2$ with
$k\log q=o(q)$,
\[
 \boxed{\displaystyle
 \dim_\Q V_k^-(q)\geqslant D_k(q)
 \geqslant(c_*-o(1))\sqrt{\frac{u}{k\log u}} .}
\]
The same lower bound holds for the reciprocal of the simultaneous
approximation exponent \eqref{eq:omega} of
$(\zeta^-(k,a/q))_{a\in\mathcal I_q}$.
\end{theorem}

In particular, for every fixed $k\geqslant2$ and all sufficiently
large $q$ we have
\[
 D_k(q)>\sqrt{\frac{q}{k\log q}}\,
 \begin{cases}
 0.63994 & \text{if $q$ is even},\\
 0.905   & \text{if $q$ is odd}.
 \end{cases}
\]
The larger constant for odd $q$ comes from passing to modulus $2q$.

\begin{theorem}[Irrational values]\label{thm:irr}
Uniformly for integers $2\leqslant k\leqslant\log\log q$ as $q\to\infty$,
\[
 \boxed{\displaystyle
 N_k(q)\geqslant\left(\frac{c_*^2}{8}-o(1)\right)
 \frac{\varphi(q)\log\log q}{k\log q}.}
\]
Consequently $N_k(q)>\varphi(q)/(20\log q)$ throughout this range
for all sufficiently large $q$. For every fixed $k\geqslant2$,
\[
 \lim_{q\to\infty}\frac{N_k(q)\log q}{\varphi(q)}=+\infty .
\]
The same lower bounds hold for the number of irrational values
among $\zeta(k,a/q)$ with $a\in (\Z/q\Z)^\times$.
\end{theorem}

\begin{theorem}[Values outside a subspace]\label{thm:escape}
Fix an integer $m\geqslant1$. Uniformly for $2\leqslant k\leqslant\log\log q$
and all $\Q$-vector subspaces $U\subset\R$ containing $1$ and of
dimension at most $m$,
\[
 \boxed{\displaystyle
 \bigl|\{a\in\mathcal I_q:\zeta^-(k,a/q)\notin U\}\bigr|
 \geqslant\left(\frac{c_*^2}{8}-o(1)\right)
 \frac{\varphi(q)\log\log q}{k m^2\log q}.}
\]
The same bound holds for the number of $a\in(\Z/q\Z)^\times$
such that $\zeta(k,a/q)\notin U$.
The subspace may depend on both $q$ and $k$.
\end{theorem}

For $U=\Q+\Q\pi^k$, Theorem~\ref{thm:escape} gives at least
$(c_*^2/32-o(1))\varphi(q)\log\log q/(k\log q)$ indices $a$ for which
$1,\pi^k,\zeta^-(k,a/q)$ are linearly independent over $\Q$.
For comparison, the dimension argument alone guarantees at least
$D_k(q)-1$ such indices, since adjoining $U$ accounts for at most
one dimension modulo $\Q$.

\subsection*{Outline}
After reducing to residue classes, we construct an integer polynomial
with small moments in Section~\ref{sec:moment}. In Section~\ref{sec:weighted}
a putative column dependence would force a sequence to satisfy
both a recurrence and a weighted $Q$-step difference identity.
The component at the root $1$ gives a contradiction, proving the
rank assertion needed for Theorem~\ref{thm:main}.
For the counting theorems we must restrict both the polynomial
and its shifts. Section~\ref{sec:local-shifts} constructs interpolants
at the sign changes of a real kernel. Section~\ref{sec:local-arith}
then gives a dimension bound on sumsets. In Section~\ref{sec:counting}
we find such a sumset among the residues whose values belong to $U$,
unless the conclusion of Theorem~\ref{thm:escape} already holds.
The arguments for Theorems~\ref{thm:main}--\ref{thm:escape} are
independent of arithmetic tensor geometry. Appendix~\ref{app:atg}
deduces joint linear independence at a fixed denominator from
External input~\ref{in:dir}.

\section{Residue classes and simultaneous approximation}
\subsection{The odd part on a residue class}
For each positive integer $m$, let $d_m=\lcm(1,\ldots,m)$.
By \eqref{eq:opposite},
\begin{equation}\label{eq:reflection}
 \zeta^-(k,1-x)=(-1)^{k-1}\zeta^-(k,x),\qquad
 \zeta^+(k,1-x)=(-1)^k\zeta^+(k,x).
\end{equation}
For $q=2$ the unique unit is its own negative. Following
\cite[Section~4]{LL}, we set $V_k^\pm(2)=\Q\zeta^\pm(k,1/2)$
directly, since the range $1\leqslant a<q/2$ is empty.
As $\zeta(k,1/2)=(2^k-1)\zeta(k)$, we have $V_k(2)=\Q\zeta(k)$.
For even $k$ this is $V_k^+(2)$ and $V_k^-(2)=\{0\}$.
For odd $k$ the two subspaces are interchanged.

In the proofs $Q$ denotes an auxiliary modulus. To keep the
coefficient matrices integral, for $Q\in\Z_{>0}$ and $c\in\Z/Q\Z$ write
\begin{equation}\label{eq:normalization}
 \xik{Q}{c}\coloneqq
 \sum_{\substack{m\geqslant1\\m\equiv c\pmod Q}}\frac1{m^k}
 +(-1)^{k-1}\!\sum_{\substack{m\geqslant1\\m\equiv-c\pmod Q}}\frac1{m^k}.
\end{equation}
Then $\xik{Q}{c}=Q^{-k}\zeta^-(k,c/Q)$ for $1\leqslant c<Q$, and
$\xik{Q}{-c}=(-1)^{k-1}\xik{Q}{c}$ for all $c$. At the classes
equal to their own negatives we have
\[
 \xik{Q}{0}=(1-(-1)^k)Q^{-k}\zeta(k),\qquad
 \xik{Q}{Q/2}=(2^k-1)\xik{Q}{0}\quad(2\mid Q).
\]
Write $\boldsymbol{\xi}_{k,Q}=(\xik{Q}{c})_{c\bmod Q}$.
For $E\subset\Z/Q\Z$, denote its restriction to $E$ by
$\xilist{Q}{E}$ and set
\[
 \mathcal D_{k,Q}(E)\coloneqq
 \dim_\Q\Span_\Q\big(\{1\}\cup\{\xik{Q}{c}:c\in E\}\big)-1.
\]
Hence $\mathcal D_{k,q}((\Z/q\Z)^\times)=D_k(q)$.

\subsection{Simultaneous approximation}

For a real vector $x$ of length $l$ set
$d_\Z(x)=\min\limits_{w\in\Z^l}\|x-w\|_\infty$ and define
\begin{equation}\label{eq:omega}
 \omega(x)\coloneqq\sup\left\{\gamma\geqslant0 :
 d_\Z(tx)\leqslant t^{-\gamma}
 \text{ for infinitely many integers }t\geqslant1\right\}.
\end{equation}
We use $1/\infty=0$. If $y=Mx+u$ with rational $M,u$, choose an
integer $L\geqslant1$ clearing their denominators. For a nearest
integer vector $w$ to $tx$, the vector $LMw+Ltu$ is integral. Hence
$d_\Z(Lty)\leqslant \|LM\|_{\infty\to\infty}d_\Z(tx)$.
An arbitrarily small decrease of any positive admissible exponent
absorbs the fixed factors, giving $\omega(y)\geqslant\omega(x)$.
Applying this in both directions gives equality when the two lists
of coordinates, each augmented by $1$, have the same rational span.

If $1,x_{i_1},\ldots,x_{i_D}$ form a basis of that space, then
\begin{equation}\label{eq:dir-dim}
 D\geqslant 1/\omega(x).
\end{equation}
For $D=0$ the coordinates are rational, so $\omega(x)=\infty$. Otherwise let $y$ denote the vector
of the $D$ chosen coordinates, with $\omega(y)=\omega(x)$. Divide the unit cube into $M^D$
equal cubes of side $1/M$ and use the fractional parts of $jy$,
$0\leqslant j\leqslant M^D$. Two lie in the same cube. Taking their
difference gives $1\leqslant t\leqslant M^D$ with
$d_\Z(ty)\leqslant M^{-1}\leqslant t^{-1/D}$. Such $t$ are unbounded
as $M$ grows, since $ty$ is never integral. This proves
\eqref{eq:dir-dim}.

\begin{lemma}\label{lem:unit}
For $u$ as in Theorem~\ref{thm:main}, the vectors
$\boldsymbol{\xi}_{k,u}$ and $(\zeta^-(k,a/q))_{a\in\mathcal I_q}$
have the same rational span and the same simultaneous exponent.
\end{lemma}
\begin{proof}
We give the distribution argument of \cite[Lemma~4.1 and
Corollary~4.2]{LL} in the normalization \eqref{eq:normalization}.
For $q=pq'$ with $p$ prime, $q'\geqslant2$ and $1\leqslant a<q'$,
partitioning a residue class modulo $q'$ into its $p$ lifts gives
\[
 p^k\zeta^\pm\left(k,\frac{a}{q'}\right)
   =\sum_{j=0}^{p-1}\zeta^\pm\left(k,\frac{a+jq'}{q}\right).
\]
For the reflected term the lifts are those of $q'-a$, in reverse
order, since
$q-(a+jq')=(q'-a)+(p-1-j)q'$.
For a unit $a\bmod q'$, retaining only unit lifts and multiplying
the odd-part identity by $q^{-k}$ gives
\[
 \sum_{\substack{b\bmod q,\ b\equiv a\pmod {q'}\\ \gcd(b,q)=1}}
       \xik{q}{b}
 =
 \begin{cases}
 \xik{q'}{a} & (p\mid q'),\\
 \xik{q'}{a}-p^{-k}\xik{q'}{p^{-1}a} & (p\nmid q').
 \end{cases}
\]
If $p\mid q'$, every lift is a unit. Otherwise exactly one lift is
divisible by $p$. The removed terms have the form $m=pn$ with
$n\equiv\pm p^{-1}a\pmod{q'}$, giving the factor $p^{-k}$.
In this case the operator on the right is $I-p^{-k}\Pi$ for a
permutation $\Pi$ of finite order $l$, with inverse
$(1-p^{-kl})^{-1}\sum_{j=0}^{l-1}p^{-kj}\Pi^j$.
For $q'=1$, summing \eqref{eq:normalization} over the units modulo
$p$ gives $(1-p^{-k})\xik{1}{0}$ directly.

For $c\bmod u$, removing $g=\gcd(c,u)$ gives
$\xik{u}{c}=g^{-k}\xik{u/g}{c/g}$. This includes $c=0$, with $u/g=1$.
Applying the preceding identity at each prime step from $u/g$ to $u$
expresses every coordinate in the span of the units at $u$.
If $u=2q$ with $q$ odd, each unit modulo $q$ has exactly one unit
lift modulo $2q$. Thus the vector of unit values at $2q$, ordered by
reduction modulo $q$, is obtained from the one at $q$ by the invertible
map $I-2^{-k}\Pi$. Pairing opposite units at $q$ and multiplying by
$q^k$ gives $V_k^-(q)$ by \eqref{eq:normalization}.
The exponents agree by the preceding observation.
\end{proof}

\section{A polynomial with small moments}\label{sec:moment}
We first construct one polynomial for use in both arguments.
In the dimension problem all exponents are permitted. In the
counting problem the permitted exponents may be sparse.

Let $T_i(\cos\theta)=\cos(i\theta)$ be the Chebyshev polynomials,
and put
\[
 h(y)=\frac4\pi\sum_{j=0}^\infty
 \frac{(-1)^jT_{2j+1}(y)}{(2j+1)\cosh((2j+1)\mu_0)},\qquad
 \nu=1/\kappa.
\]
The series converges uniformly on $[-1,1]$ since $|T_i|\leqslant1$
there. In particular $h$ is continuous and $h(\pm1)=\pm\kappa$.
The alternating partial sums
of lengths eight and nine give
$0.6495364535551<\kappa<0.6495364536288$. In particular
\[
 0.05119159174<\frac{c_*^2}{8}=\frac{\mu_0\kappa}{16}
     <0.05119159176 .
\]
For a rational check one may use $3.14159265358979<\pi<3.14159265358980$
and the Taylor polynomial of $\cosh x$ through degree $160$. On
$0\leqslant x\leqslant22$ the tail is at most $2x^{162}/162!$,
by the ratio of consecutive terms. These intervals also give the
numerical bounds in Section~\ref{sec:intro}.

On $\ee^{-\mu_0}<|w|<\ee^{\mu_0}$ the function
$g(w)=h((w+w^{-1})/2)$ is holomorphic, by
$T_i((w+w^{-1})/2)=(w^i+w^{-i})/2$ and local uniform convergence.
It satisfies
\begin{equation}\label{eq:strip}
 |\Re g(w)|\leqslant1 .
\end{equation}
Indeed, insert the factor $\rho^{2j+1}$ in the series with
$0<\rho<1$. On either boundary $w=\ee^{\pm\mu_0+\ii\theta}$ the real part
is $(4/\pi)\Re\arctan(\rho \ee^{\ii\theta})$. Its modulus is at most one,
since $2\Re\arctan z$ is the principal argument of $(1+\ii z)/(1-\ii z)$,
which lies in the right half-plane for $|z|<1$.
The damped series converges uniformly on the closed annulus.
Apply the maximum principle to both signs of its real part, then
let $\rho\uparrow1$ at each interior point.

Let $k\geqslant2$, $k\log Q=o(Q)$ and $\calA\subset\Z/Q\Z$
have size $r\geqslant 2k\log Q$. Fix $0<a<\mu_0$ and
$\delta,\eta_0>0$. For a positive integer $d$ set
\begin{equation}\label{eq:params}
 \begin{gathered}
 H=\frac{\nu k d\log Q}{Q},\qquad
 S=\sqrt{2a(rd/Q)H}-(1+\delta)H,\\
 T=Q\left\lceil\frac{2(\nu+\eta_0)d}{Q}\right\rceil,\qquad
 \ell=T/Q+1.
 \end{gathered}
\end{equation}
Here and below a statement for large $Q$ and then large $d$ allows
the threshold for $d$ to depend on $Q,k$ and the fixed parameters.

\begin{lemma}\label{lem:moment}
For all sufficiently large $Q$ and then all sufficiently large $d$
there is a nonzero $P\in\Z[X]$ of degree at most $d$, supported on
exponents in $\calA$ modulo $Q$, such that
\begin{align}
 \log\|P\|_1&\leqslant(1+\delta)H,\qquad
 2\ord_1 P>k\ell,\label{eq:mom-height}\\
 |\ee^{-dz/2}P(\ee^z)|&\leqslant
 C_a\exp\left(-S+\frac{\nu d}{2}
 (|\Re z|+C'_a|\Im z|)\right)\qquad (z\in\C).
 \label{eq:mom-analytic}
\end{align}
Here $\|P\|_1$ is the sum of the absolute values of the coefficients
and $\ord_x P$ is the order of vanishing at $x$.
\end{lemma}
\begin{proof}
For each allowed $j$ in $[0,d]$ choose $y_j\in[-1,1]$ with
$h(y_j)=\kappa(2j/d-1)$, using continuity. Sums over $j$
in the moment construction are restricted to the allowed positions.
Take trial vectors
$(u_j)$ of integers between zero and $J=\lfloor \ee^{(1+\delta/2)H}\rfloor$
on these positions, zero elsewhere. There are $rd/Q+O(Q)$ allowed
positions, independently of their arrangement in each period.
Since $\log(J+1)\geqslant(1+\delta/2)H$, the logarithm of the number
of trials is at least $(1+\delta/2+o_d(1))(rd/Q)H$.

Record each real moment $\sum_j u_j T_i(y_j)$, $i\geqslant0$, in
intervals of length $\ee^{-S+ai}$. As its modulus is at most $(d+1)J$,
one interval suffices for $ai\geqslant M=S+\log(2(d+1)J)$.
For the other indices the number of intervals is at most
$1+\ee^{M-ai}$. Thus the logarithm of the number of records is at most
\[
 \sum_{0\leqslant i<M/a}(M-ai+\log 2)
 \leqslant \frac{M_+^2}{2a}+O_a(M_++1)
 \leqslant (1+o_d(1))(rd/Q)H,
\]
where $M_+=\max(M,0)$ and
$M\leqslant\sqrt{2a(rd/Q)H}-(\delta/2)H+\log(2(d+1))$.
The last two terms have negative sum for large $d$ at fixed $Q,k$.

In addition, record exactly the integers $\sum_j u_j\binom ji$
for $0\leqslant i<m=\lfloor k\ell/2\rfloor+1$.
We have $m\asymp kd/Q$ and $m<d/2$ for large $Q$ and then large
$d$. Each such integer lies between $0$ and $(d+1)J\binom di$.
Since $\binom di\leqslant(\ee d/i)^i$ for $1\leqslant i<m$ and
$x\log(\ee d/x)$ is increasing up to $d$, the additional logarithmic
cost is at most
\[
 O\big(m(H+\log(d+1))+m^2\log(\ee d/m)\big).
\]
Dividing by $(rd/Q)H$ gives an upper bound
\[
 O_{\delta,\eta_0}\left(\frac{k}{r}
   \left(1+\frac{\log(\ee d/m)}{\log Q}\right)\right)+o_d(1)
 =O_{\delta,\eta_0}(1/\log Q)+o_d(1).
\]
Here $d/m\ll Q/k$ and $r\geqslant2k\log Q$. First take $Q$
large enough to bound the first error by $\delta/8$, then take $d$
large enough that the total of the vanishing errors from the
trials and both records is below $\delta/8$.
Two distinct trials therefore have the same records. Write $p_j$
for their differences and $P(X)=\sum_j p_jX^j$.
Then $[X^i]P(1+X)=\sum_j p_j\binom ji=0$ for $i<m$, so
$2\ord_1P\geqslant 2m>k\ell$.
Also $\log\|P\|_1\leqslant\log(d+1)+(1+\delta/2)H
\leqslant(1+\delta)H$ for large $d$ at fixed $Q,k$.

Let $a'=(a+\mu_0)/2$ and $C'_a=\max_{|w|=\ee^{a'}}|\Im g(w)|$.
The Laurent coefficients $b_i(z)$ of
$\exp(\nu dz g(w)/2)$ satisfy $b_i(z)=b_{-i}(z)$. By
\eqref{eq:strip} and Cauchy's formula, for $i\geqslant0$,
\[
 |b_i(z)|\leqslant \ee^{-a'i}
 \exp\left(\frac{\nu d}{2}(|\Re z|+C'_a|\Im z|)\right).
\]
At $w=\ee^{\ii\arccos y_j}$ the function equals
$\ee^{(j-d/2)z}$. Sum against $p_j$, pair opposite Laurent indices
and use $|\sum_j p_jT_i(y_j)|\leqslant \ee^{-S+ai}$. This proves
\eqref{eq:mom-analytic} with
$C_a=1+2\sum_{i\geqslant1}\ee^{-(a'-a)i}$.
\end{proof}

\section{Consecutive shifts and the dimension bound}\label{sec:weighted}

For this section we allow every residue class modulo $Q$.
We combine the tails occurring in \cite[Lemma~3.3]{LL} with a polynomial
from Lemma~\ref{lem:moment}. A long enough interval of shifts makes
it possible to separate the rational column from the period columns
by a difference equation. This avoids a lower bound for the absolute
value of any specified linear form.

\subsection{A grid and its finite corrections}\label{sec:grid}

Fix $k\geqslant2$. For an integer $T\geqslant0$ divisible by $Q$, put
\begin{equation}\label{eq:grid}
 \ell=T/Q+1,\qquad
 C_Q=\prod_{p\mid Q}p^{\lceil k\ell/(p-1)\rceil},\qquad
 W(z)=\frac{C_Q}{(\ell!)^k}\prod_{i=0}^{\ell-1}(z-Qi)^k.
\end{equation}
Here $p$ always denotes a prime. The factor $C_Q$ is recomputed
for each grid, with its dependence on $k,\ell$ implicit. For
$s\in\{0,\ldots,T\}$ define
\[
 K(s)=\sum_{m\geqslant1}(Qm+s)^{-k},\qquad
 h_s=\sum_{\substack{1\leqslant j\leqslant s\\j\equiv s\pmod Q}}j^{-k}.
\]
The terms up to $s$ in its residue class form $h_s$ and the
remaining terms form $K(s)$. Splitting also at $T-s\equiv-s\pmod Q$
gives
\begin{equation}\label{eq:grid-tail}
 K(s)+(-1)^{k-1} K(T-s)
   =\xik{Q}{s}-h_s-(-1)^{k-1} h_{T-s}.
\end{equation}

\begin{lemma}\label{lem:grid-clear}
For every integer $0\leqslant s\leqslant T$,
the three numbers
\[
 W(s),\qquad d_\ell^k W(s)h_s,\qquad d_\ell^k W(s)h_{T-s}
\]
are integers. Moreover, for an absolute constant $C$,
\begin{equation}\label{eq:grid-cost}
 \log d_\ell\leqslant C\ell,\qquad
 \max_{0\leqslant s\leqslant T}|W(s)|
 \leqslant Q\exp\{k\ell(\log(\ee Q)+\mathcal P_Q)\},\qquad
 \mathcal P_Q=\sum_{p\mid Q}\frac{\log p}{p-1}=o(\log Q).
\end{equation}
\end{lemma}

\begin{proof}
At grid points all three numbers vanish. Elsewhere a denominator
in $h_s$ or $h_{T-s}$ is $|s-Qi|^k$ for some $0\leqslant i<\ell$.
Indeed the bases of these denominators have the forms $s-Qi$
and $T-s-Qj=Q(\ell-1-j)-s$, respectively.
For $p\nmid Q$, at least $\lfloor\ell/p^a\rfloor$ factors in
$\prod_{i=0}^{\ell-1}(s-Qi)$ are divisible by $p^a$. Thus the
$p$-adic valuation is at least $v_p(\ell!)$. Deleting the factor
$s-Qi$ for any one $i$ leaves a valuation at least
\[
 \sum_{1\leqslant a,\ p^a\leqslant\ell}
       (\lfloor\ell/p^a\rfloor-1)
       =v_p(\ell!)-v_p(d_\ell).
\]
Taking $k$th powers gives the claim at $p\nmid Q$. For $p\mid Q$
the factor $C_Q$ supplies at least $k v_p(\ell!)$ powers of $p$,
since $v_p(\ell!)=\sum_{a\geqslant1}\lfloor\ell/p^a\rfloor
\leqslant\ell/(p-1)$. This works even after deleting a grid factor.

For the first bound in \eqref{eq:grid-cost}, write
$\log d_\ell=\sum_{j\geqslant1}\sum_{p\leqslant\ell^{1/j}}\log p$.
The elementary estimate $\sum_{p\leqslant y}\log p\leqslant4y\log 2$
for $y\geqslant2$ follows by bounding the product of primes in
$(2^{j-1},2^j]$ by $\binom{2^j}{2^{j-1}}$ and summing up to
$j=\lceil\log y/\log 2\rceil$. The terms with $j\geqslant2$ in the
formula for $\log d_\ell$ contribute $O(\sqrt\ell\log(2\ell))$.
The second follows from $|s-Qi|\leqslant T<Q\ell$,
$\ell!\geqslant(\ell/\ee)^\ell$ and
$\log C_Q\leqslant k\ell\mathcal P_Q+\log Q$.
For every fixed $B>1$, the sum defining $\mathcal P_Q$ is at most
$O_B(1)+(\log Q)/(B-1)$. Let $Q\to\infty$ and then $B\to\infty$.
\end{proof}

\subsection{Separating the rational column}

Take $0<a<\mu_0$ and fix small positive constants $\delta,\eta_0$.
Let $Q$ be large with $k\log Q=o(Q)$. Then $Q\geqslant 2k\log Q$,
so we can apply Lemma~\ref{lem:moment} with $\calA=\Z/Q\Z$ and $r=Q$.
For this pair $(Q,k)$ choose one sufficiently large degree parameter
$d\geqslant Q$ and one corresponding nonzero polynomial $P$.
We shall hold them fixed while taking powers of $P$. In the notation
of that lemma,
\[
 \lambda=\frac{\nu k d}{Q},\qquad
 H=\lambda\log Q,\qquad S=\sqrt{2adH}-(1+\delta)H,\qquad
 R=\ord_1 P>\lambda .
\]
Indeed, \eqref{eq:params} and \eqref{eq:mom-height} give
$R>(\nu+\eta_0)kd/Q$.
We now choose a new grid for each positive integer $v$. Set
\begin{align*}
 N&=vd, & P(X)^v&=\sum_{j=0}^{N} c_jX^j,\\
 b_0&=\Big\lceil\frac{(\nu-1)N}{2}\Big\rceil, &
 T&=Q\Big\lceil\frac{N+2b_0+Q+kd}{Q}\Big\rceil,\qquad
 b_1=T-N-b_0 .
\end{align*}
Use $W,\ell$ from \eqref{eq:grid} for this $T$. We have
\begin{equation}\label{eq:grid-range}
 b_1-b_0\geqslant Q+kd,\quad
 T=\nu N+O_{Q,k,d}(1),\quad
 \deg W=k\ell=\lambda v+O_{Q,k,d}(1)<vR
\end{equation}
for all sufficiently large $v$.

For fixed $v$ and each shift $b_0\leqslant b\leqslant b_1$ in $\Z$, define the linear form
\begin{align}
 S_b&=\sum_{j=0}^N c_j W(b+j)\big(K(b+j)+(-1)^{k-1} K(T-b-j)\big)
 \notag\\
 &=r_b+\sum_{c\bmod Q}A_{b,c} \xik{Q}{c},\label{eq:shifted-rows}\\
 A_{b,c}&=\sum_{\substack{0\leqslant j\leqslant N\\b+j\equiv c\pmod Q}}
       c_j W(b+j),\qquad
 r_b=-\sum_{j=0}^N c_j W(b+j)(h_{b+j}+(-1)^{k-1} h_{T-b-j}).
 \notag
\end{align}
This uses \eqref{eq:grid-tail}. Lemma~\ref{lem:grid-clear}
makes $A=(A_{b,c})$ integral and $d_\ell^k\mathbf r$ integral,
where $\mathbf r=(r_b)_b$.

For comparison with \cite[Lemma~3.3]{LL}, pair opposite classes in
\eqref{eq:shifted-rows}. Since $W$ vanishes on the grid, $A_{b,0}=0$.
By \eqref{eq:normalization},
\begin{equation}\label{eq:rho}
 \begin{aligned}
 S_b={}&r_b+Q^{-k}\!\sum_{1\leqslant a<Q/2}
 \bigl(A_{b,a}+(-1)^{k-1}A_{b,Q-a}\bigr)\zeta^-\left(k,\frac aQ\right)\\
 &+\begin{cases}
   (2^k-1)A_{b,Q/2}\xik{Q}{0}&\text{if $Q$ is even},\\
   0&\text{if $Q$ is odd}.
 \end{cases}
 \end{aligned}
\end{equation}
The sum in \eqref{eq:rho} includes the nonunit classes in the indicated
range. The midpoint, when present, is counted only once. In the
rank argument we use the unpaired columns of \eqref{eq:shifted-rows}.
These are already dependent. In fact, for large $v$,
\[
 \sum_{c\bmod Q}A_{b,c}=\sum_j c_jW(b+j)=0
\]
because $k\ell<vR=\ord_1(P^v)$ implies
$\sum_j c_j\binom ji=0$ for $0\leqslant i\leqslant k\ell$,
and $W(b+j)$ is a linear combination of these binomial polynomials
in $j$. We need only separate the rational column from their span.

\begin{lemma}\label{lem:rank}
For all sufficiently large $v$, $\mathbf r\notin\operatorname{im}_{\C}A$.
\end{lemma}
\begin{proof}
Suppose $\mathbf r=Az$ and extend the entries of $z$ periodically
with period $Q$. Then
\[
 f(s)=W(s)(-z_s-h_s-(-1)^{k-1} h_{T-s})\qquad(0\leqslant s\leqslant T)
\]
satisfies $\sum\limits_{j=0}^N c_jf(b+j)=0$ for every shift in the
indicated interval. Factor $P=X^\alpha P_0$ with $P_0(0)\ne0$
and put $d'=\deg P_0$. The recurrence with characteristic
polynomial $P_0^v$ has nonzero first and last coefficients. Thus
on the interval
\[
 I=[b_0+v\alpha,\ b_1+v\alpha+vd']\cap\Z
\]
the values of $f$ extend uniquely to a two-sided sequence
$\widetilde f$ satisfying $P_0(\mathsf S)^v\widetilde f=0$, where
$\mathsf S$ advances the argument by one. Indeed
$\alpha+d'\leqslant d$ gives $I\subset[0,T]$. The recurrence
starting at $b+v\alpha$ holds at every possible starting index in
$I$ for a segment of length $vd'+1$. Given the first $vd'$ values,
the last coefficient determines all successive terms to the right,
reproducing all of $I$, and the constant coefficient gives the
extension to the left. If $e_\theta$ denotes
the multiplicity of the root $\theta$ of $P_0$, then
\[
 \widetilde f(s)=\sum_{\theta}\theta^s P_\theta(s),
 \qquad \deg P_\theta<ve_\theta .
\]
Indeed, for any polynomial $U$,
$(\mathsf S-\theta)(\theta^s U(s))=
\theta^{s+1}(U(s+1)-U(s))$.
The coprime primary factors give a direct sum of these solution
spaces, of total dimension $vd'$, the order of the recurrence.

The polynomial identity
$(s-T)^kW(s+Q)=(s+Q)^k W(s)$ gives, for $s,s+Q\in I$,
\begin{equation}\label{eq:shift-difference}
 (s-T)^k\widetilde f(s+Q)-(s+Q)^k\widetilde f(s)
     =-W(s)-W(s+Q).
\end{equation}
In fact $h_{s+Q}-h_s=(s+Q)^{-k}$ and
$h_{T-s-Q}-h_{T-s}=-(T-s)^{-k}$. Periodicity cancels $z_s$.
The difference of the brackets in $f$ is therefore
\[
 -(s+Q)^{-k}+(-1)^{k-1}(T-s)^{-k}
 =-(s+Q)^{-k}-(s-T)^{-k}.
\]
Here $0\leqslant s\leqslant T-Q$. Multiplication by
$(s+Q)^k W(s)=(s-T)^kW(s+Q)$ proves \eqref{eq:shift-difference}
without dividing by a possibly zero grid value.

Form the difference of the two sides of \eqref{eq:shift-difference}
on $\Z$ using $\widetilde f$. The part with base $\theta$ contributed
by $\widetilde f$ has polynomial degree at most $ve_\theta-1+k$.
The two additional polynomials have degree $k\ell<vR$ and $e_1=R$.
Hence the difference is annihilated by $\mathcal R(\mathsf S)$ with
\[
 \mathcal R(X)=\prod_\theta(X-\theta)^{ve_\theta+k},\qquad
 \deg\mathcal R=vd'+k\,\#\{\theta:P_0(\theta)=0\}\leqslant vd'+kd.
\]
As $P_0(0)\ne0$, the constant term of $\mathcal R$ is nonzero.
The difference vanishes on the consecutive integers in
$I\cap(I-Q)$, whose number is
\[
 vd'+b_1-b_0-Q+1\geqslant vd'+kd+1 .
\]
The two-sided recurrence now forces the difference to vanish on
all of $\Z$. Translation by $Q$ and multiplication by a polynomial
in $s$ preserve each exponential base $\theta$. Even when two bases
have the same $Q$th power, the decomposition for the \emph{one-step}
shift distinguishes them. Equating the two components with base $1$
gives the polynomial identity
\[
 (z-T)^k P_1(z+Q)-(z+Q)^k P_1(z)=-W(z)-W(z+Q).
\]
Dividing by $(z+Q)^k W(z)$ in $\C(z)$ shows that $J=P_1/W$
satisfies
\[
 J(z+Q)-J(z)=-(z+Q)^{-k}-(z-T)^{-k}.
\]
For $U\in\C(z)$ put
$\mathcal L(U)=\sum\limits_{b\in Q\Z}[w^{-k}]U(b+w)$.
Only poles contribute, so this sum is finite and
$\mathcal L(U(\,\cdot+Q))=\mathcal L(U)$ by reindexing.
The left side has sum zero. The distinct points $-Q$ and $T$ belong
to $Q\Z$ and each contributes $-1$ on the right, a contradiction.
\end{proof}

\subsection{Exponential rates for the whole family}

The rows $(p_b,x_b)=d_\ell^k(r_b,A_{b,\cdot})$ are integral and satisfy
$p_b+x_b\cdot\boldsymbol{\xi}_{k,Q}=d_\ell^k S_b$.
For all sufficiently large $v$, Lemma~\ref{lem:rank} gives
\begin{equation}\label{eq:constant-axis}
 (1,0,\ldots,0)\in
 \Span_{\Q}\{(p_b,x_b):b_0\leqslant b\leqslant b_1\}.
\end{equation}
Indeed, the ranks over $\Q$ and $\C$ are equal, so some rational
row vector annihilates $A$ and pairs nontrivially with $\mathbf r$.
The corresponding combination of the integral rows is a nonzero
multiple of $(1,0,\ldots,0)$. Only the original rows will enter
the height estimates.

\begin{lemma}\label{lem:rates}
For all sufficiently large $Q$ and then all sufficiently large $v$,
\[
 \max_b\|(p_b,x_b)\|_\infty\leqslant \ee^{B_*v},\qquad
 \max_b|p_b+x_b\cdot\boldsymbol{\xi}_{k,Q}|\leqslant \ee^{-A_*v},
\]
where $A_*,B_*>0$ are independent of $v$ and can be chosen with
\[
 B_*=(2+\delta+o(1))H,\qquad
 A_*=(1+o(1))\sqrt{2adH}
\]
as $Q\to\infty$ with $k\log Q=o(Q)$.
\end{lemma}
\begin{proof}
Since $h_s\leqslant\zeta(k)\leqslant2$ and $\sum_j|c_j|\leqslant\|P\|_1^v$,
\[
 \max_b\|(p_b,x_b)\|_\infty
 \leqslant4d_\ell^k\|P\|_1^v\max_{0\leqslant s\leqslant T}|W(s)|.
\]
Use \eqref{eq:grid-cost} and $k\ell/v\to\lambda$ to obtain
\[
 \limsup_v\frac1v\log\max_b\|(p_b,x_b)\|_\infty
 \leqslant (1+\delta)H+
      \lambda\big(\log(\ee Q)+\mathcal P_Q+C\big).
\]

For the values define
\[
 E_1(z)=\ee^{-bz}P(\ee^{-z})^v,\qquad
 E_2(z)=\ee^{-(T-b)z}P(\ee^z)^v,\qquad \rho=k/Q .
\]
Both $b+N/2$ and $T-b-N/2$ belong to $[\nu N/2,T]$.
For $|z-t|\leqslant\rho$, $t\geqslant0$, the bound in
Lemma~\ref{lem:moment} gives
\[
 |E_i(z)|\leqslant C_a^v\exp\{-vS+(T+\nu N(1+C'_a)/2)\rho\},
 \qquad i=1,2 .
\]
Indeed each centering exponential has modulus at most
$\exp(-\nu Nt/2+T\rho)$, while the centered polynomial to the
power $v$ contributes at most
$C_a^v\exp(-vS+\nu N(t+(1+C'_a)\rho)/2)$.

Expanding $(\ee^{Qt}-1)^{-1}=\sum_{m\geqslant1}\ee^{-Qmt}$
for $t>0$ and integrating term by term gives
\[
 K(s)=\int_0^\infty
       \frac{t^{k-1}\ee^{-st}}{(k-1)!(\ee^{Qt}-1)}\,dt .
\]
Substitution into \eqref{eq:shifted-rows} gives
\[
 S_b=\int_0^\infty
 \frac{t^{k-1}}{(k-1)!(\ee^{Qt}-1)}
 \big(W(-\partial_t)E_1(t)+
       (-1)^{k-1} W(T+\partial_t)E_2(t)\big)\,\mathrm dt .
\]
Indeed $-\partial_t$ on $\ee^{-st}$ and $T+\partial_t$ on
$\ee^{-(T-s)t}$ both act by $s=b+j$. These sums of exponentials
are finite, and the kernel is integrable for $k\geqslant2$.
On the disk used above, Cauchy's inequality for the $i$th
derivative at $t$, $i\leqslant k\ell$, costs at most
$i!\rho^{-i}\leqslant(k\ell/\rho)^i=(Q\ell)^i$ times the supremum.
The constant terms in the linear factors of the two operators
are bounded in modulus by $T$. Thus either operator costs at most
\[
 \frac{C_Q}{(\ell!)^k}(T+Q\ell)^{k\ell}
 \leqslant Q\exp\{k\ell(\log(2\ee Q)+\mathcal P_Q)\},
\]
since $T<Q\ell$ and $\ell!\geqslant(\ell/\ee)^\ell$. The integral kernel has finite mass
$Q^{-k}\zeta(k)$ for $k\geqslant2$. Using
$T\rho/v\to\lambda$ and $\nu N\rho/v=\lambda$, we deduce
\begin{align*}
 \limsup_v\frac1v\log\max_b|p_b+x_b\cdot\boldsymbol{\xi}_{k,Q}|
 &\leqslant-S+\log C_a\\
 &\quad+\lambda\big(1+(1+C'_a)/2+\log(2\ee Q)+\mathcal P_Q+C\big).
\end{align*}
Choose $B_*$ and $-A_*$ to be the respective upper bounds plus one.
For fixed $a,\delta,\eta_0$ we have $H=\lambda\log Q\to\infty$
since $d\geqslant Q$, and $\mathcal P_Q=o(\log Q)$. Substituting
$S$ gives
\[
 B_*=(2+\delta+o(1))H,\qquad
 A_*=\sqrt{2adH}-(2+\delta+o(1))H.
\]
The latter is positive eventually, since $H/d=\nu k\log Q/Q=o(1)$.
These are choices of bounds for the whole family of rows.
\end{proof}

\begin{proof}[Proof of Theorem~\ref{thm:main}]
Fix $Q,k,d$ as above. For a large integer $t$ choose
$v=\lceil\log(4t)/A_*\rceil$ and a nearest integral vector
$w\in\Z^Q$ to $t\boldsymbol{\xi}_{k,Q}$. By \eqref{eq:constant-axis}
the vector $(t,w)$ cannot annihilate every row, since it pairs to
$t\ne0$ with the first coordinate vector. Thus some original row,
possibly depending on $t$, gives a nonzero integer and hence
\[
 1\leqslant |tp_b+x_b\cdot w|
 \leqslant t \ee^{-A_*v}+Q\ee^{B_*v}d_{\Z}(t\boldsymbol{\xi}_{k,Q}).
\]
It follows that
\[
 d_{\Z}(t\boldsymbol{\xi}_{k,Q})\geqslant
 \frac{3\ee^{-B_*}}{4Q}(4t)^{-B_*/A_*}.
\]
This holds for every sufficiently large $t$, giving
$\omega(\boldsymbol{\xi}_{k,Q})\leqslant B_*/A_*$. Lemma~\ref{lem:rates} yields
\[
 \frac1{\omega(\boldsymbol{\xi}_{k,Q})}
 \geqslant \frac{A_*}{B_*}
 =\left(\frac{\sqrt{2a\kappa}}{2+\delta}+o(1)\right)
    \sqrt{\frac{Q}{k\log Q}}.
\]
Here $t\to\infty$ with $Q,k,d$ fixed, so the prefactor in the
distance bound is independent of $t$. Now take $Q=u$ as in the
theorem. We have $k\log u/u=o(1)$, and the rational change of
coordinates in Lemma~\ref{lem:unit} preserves the exponent for each
fixed $q,k$. After division by $\sqrt{u/(k\log u)}$, take the lower
limit as $q\to\infty$, then let $\delta\downarrow0$ and $a\uparrow\mu_0$.
The constant tends to $c_*$. By \eqref{eq:dir-dim},
\[
 \dim_\Q V_k^-(q)\geqslant D_k(q)
 \geqslant 1/\omega(\boldsymbol{\xi}_{k,u}).
\]
When $q$ is odd, $\sqrt{2q/\log(2q)}\sim\sqrt{2q/\log q}$.
\end{proof}

\paragraph{A direct determinant argument.}
Alternatively, Lemmas~\ref{lem:rank} and~\ref{lem:rates} yield the
dimension bound directly. Fix a basis $1,\xi'_1,\ldots,\xi'_D$ of the rational span
of $1$ and the entries of $\boldsymbol{\xi}_{k,Q}$, and put
$\boldsymbol{\xi}'=(\xi'_i)_{i=1}^D$. Write
$\boldsymbol{\xi}_{k,Q}=u_0+B\boldsymbol{\xi}'$ with fixed rational
$u_0,B$. Rewriting the forms as $p'+X'\boldsymbol{\xi}'$ amounts
to the map $(p,x)\mapsto(p+xu_0,xB)$ on rows. This map preserves the
constant axis in \eqref{eq:constant-axis}. The entries of $[p'\ X']$
are $O_{Q,k}(\ee^{B_*v})$ and have a fixed common denominator $m$.
Choose $s=\operatorname{rank}X'$ independent columns of $X'$.
Adjoining $p'$ increases their rank to $s+1$, so a minor
$\Delta$ on these columns of order $s+1$ is nonzero. Replacing
$p'$ by $p'+X'\boldsymbol{\xi}'$ preserves this minor since the other
columns span the column space of $X'$. Expansion along the
replaced column gives
\[
 m^{-(D+1)}\leqslant m^{-(s+1)}\leqslant|\Delta|
 \ll_{Q,k}\ee^{(-A_*+sB_*)v}\leqslant\ee^{(-A_*+DB_*)v},
\]
even when $s=0$ or $s$ varies with $v$. Letting $v\to\infty$
gives $D\geqslant A_*/B_*$.

\section{Sign changes and crossing a threshold}
\label{sec:local-shifts}
\subsection{A dimension bound on sumsets}
For the counting problem we need a version of the argument in which
the classes occurring in a row can be prescribed. We use sumsets
$\calA+\calB=\{a+b:a\in\calA,\ b\in\calB\}$ in $\Z/Q\Z$.

\begin{theorem}[Dimension on a sumset]\label{thm:local}
Let $2\leqslant k\leqslant\log\log Q$ and let
$\calA,\calB\subset\Z/Q\Z$ satisfy
$r=|\calA|\to\infty$ and $b=|\calB|\geqslant(\log\log Q)^4$.
For every $E$ with $\calA+\calA+\calB\subset E\subset\Z/Q\Z$,
uniformly as $Q\to\infty$,
\[
 \mathcal D_{k,Q}(E)\geqslant 1/\omega(\xilist{Q}{E})
 \geqslant(c_*-o(1))\sqrt{\frac{r}{k\log Q}}-1 .
\]
\end{theorem}

The first inequality is \eqref{eq:dir-dim}. The second is immediate
when $r<2k\log Q$ since $\sqrt2\,c_*<1$. In the remaining range
we use $P^2$ in place of $P^v$ and restrict the shifts modulo $Q$
to $\calB$. We need a way to find a nonzero value of controlled
size without a long interval of consecutive shifts.

\subsection{Crossing a prescribed threshold}
We will combine a short block of allowed powers into a polynomial
that compensates for all sign changes of a real kernel. Comparing
two overlapping blocks will then give a lower bound on the size of
an individual form at a prescribed scale.

Fix integers $k,Q,\ell\geqslant2$ and take $T=Q(\ell-1)$.
We use $W$ and $K$ from Section~\ref{sec:grid}, allowing the factor
$C_Q$ in \eqref{eq:grid} to be any real number at least one, possibly
depending on $k,\ell$. After normalization the bounds below are
uniform in this factor.
For a real polynomial $C(X)=\sum_{0\leqslant s\leqslant T} c_s X^s$ write
\[
 F(C)=\sum_s c_s W(s)\big(K(s)+(-1)^{k-1} K(T-s)\big).
\]
Take a nonzero $P\in\Z[X]$, put $i_0=\ord_0P$,
$P_0=X^{-i_0}P$, $d_0=\deg P_0$, and assume
$2d_0\leqslant T$ and $2\ord_1 P\geqslant k\ell$.
Let $\calB$ be a nonempty subset of $\Z/Q\Z$
of cardinality $b$. List in increasing order $a_0,\ldots,a_N$
all integers in $[-2i_0,T-2\deg P]$ whose residues belong to
$\calB$, assuming this list is nonempty. The polynomial
$X^{a_j}P^2$ has all its exponents in $[0,T]$, even when $a_j<0$.
We let $\ell\to\infty$ at fixed $k,Q$. The estimates are uniform
in $P,\calB$ and the allowed indices. The coefficient of $k^3\ell$
in the loss below is independent of both $k$ and $Q$.

\begin{theorem}[Crossing along allowed shifts]\label{thm:local-crossing}
There is an integer $s_0=s_0(k,\ell)$ with
$0\leqslant s_0\leqslant 2k(k\ell+2)$ such that if $N\geqslant s_0$,
then
\[
 M_j=\max_{0\leqslant h\leqslant s_0}
       |F(X^{a_{j+h}}P^2)|,\qquad 0\leqslant j\leqslant N-s_0,
\]
satisfies, for all sufficiently large $\ell$,
\begin{align*}
 M_0 &\geqslant C_Q Q^{k\ell-k} \ee^{-\Delta_\ell},&
 M_{j+1}&\geqslant \ee^{-\Delta_\ell}M_j\quad (0\leqslant j<N-s_0),\\
 \Delta_\ell&=C k^3\ell+C_{Q,k}\log^3(2\ell),&
 a_{j+s_0}-a_j&\leqslant Q\lceil s_0/b\rceil ,
\end{align*}
where $C$ is absolute and $C_{Q,k}$ may depend on $Q,k$.
In particular if $M_0>Y\geqslant M_j$ for some $Y>0$ and $j$,
one permitted shift gives
\[
          Y\ee^{-\Delta_\ell}<|F(X^{a_i}P^2)|\leqslant Y.
\]
\end{theorem}

\subsection{The adjoint kernel}

Put $f_k(u)=u^{k-1}/((k-1)!(\ee^u-1))$, with the removable value at zero,
and
\[
 L(u)=\frac{(-1)^{k\ell}}{(\ell!)^k}
       \prod_{i=0}^{\ell-1}(\partial_u-i)^k f_k(u).
\]
For $u\geqslant0$ the bound
\begin{equation}\label{eq:local-upper}
 |L(u)|\leqslant \ee^{O(k\ell\log(2k))+O_k(1)}\ee^{-u/2}
\end{equation}
follows from Cauchy's estimate on the circle of radius one about $u$.
Indeed there $|f_k|\ll_k \ee^{-u/2}$, and each derivative of order
$j\leqslant k\ell$ costs at most $j!\leqslant(k\ell)^j$.
The sum after expanding the operator is bounded by
$((k+1)\ell)^{k\ell}/(\ell!)^k$ times this maximum.

\begin{lemma}\label{lem:local-zeros}
The positive real zeros of $L$ satisfy
\begin{equation}\label{eq:local-zeros}
 \sum_{\substack{u>0\\L(u)=0}}\ord_u L\leqslant k(k\ell+2)-1,\qquad
 \sum_{\substack{u>0\\L(u)=0}}u\,\ord_u L=O(k^3\ell)+O_k(\log^3(2\ell)).
\end{equation}
Moreover $L(u)\asymp_k \ee^{-u}u^{k-1}$ and $L(u)>0$ for
$u\geqslant A_k\log(2\ell)$ with $A_k$ sufficiently large.
\end{lemma}
\begin{proof}
Write $w=\ee^{-u}$, so that $\partial_u$ acts on rational
functions of $w$ by $-w\partial_w$. Starting with $w/(1-w)$,
each differentiation raises the denominator exponent and the upper
bound on the numerator degree by at most one. Thus
$(1-\ee^{-u})^{k\ell+1}L(u)$ is a sum of polynomials of degree $<k$
in $u$ times $\ee^{-ju}$, $0\leqslant j\leqslant k\ell+1$.
A nonzero such sum with $m$ distinct real exponents has at most
$km-1$ real zeros with multiplicity. Divide by one exponential
and differentiate $k$ times. The corresponding polynomial disappears,
while every other nonzero polynomial is acted on by
$(\partial_u+\beta)^k$ with $\beta\ne0$ and remains nonzero.
Rolle's theorem with multiplicities and induction give the bound.
The tail estimate below shows that $L$ is not identically zero.

On $\Re u>0$ the series for $(\ee^u-1)^{-1}$ and its first
$k\ell$ derivatives converge locally uniformly. Factoring
$-(m+i)$ out of each $(\partial_u-i)$ acting on $\ee^{-mu}$
times a polynomial gives
\begin{equation}\label{eq:local-series}
 \ee^u L(u)=\sum_{m\geqslant1}\ee^{-(m-1)u}
     \binom{m+\ell-1}{\ell}^{k} B_m(u),
\quad
 B_m(u)=
 \prod_{i=0}^{\ell-1}\left(1-\frac{\partial_u}{m+i}\right)^k
       \frac{u^{k-1}}{(k-1)!}.
\end{equation}
In $B_m$ the coefficient of $u^{k-1}$ is $1/(k-1)!$ and that
of $u^{k-1-j}$ is $O_k((\log(2\ell))^j)$ by the elementary
symmetric sum bound and $\sum_{i<\ell}(m+i)^{-1}\leqslant1+\log\ell$.
In particular for real $u\geqslant A_k\log(2\ell)$, with $A_k$
large enough, all $B_m(u)$ are between two positive constant
multiples of $u^{k-1}$. In this range
\begin{equation}\label{eq:local-tail}
 L(u)\asymp_k \ee^{-u}u^{k-1}.
\end{equation}
For the upper estimate use, for real $v>0$,
\[
 \sum_{m\geqslant1} \ee^{-(m-1)v}\binom{m+\ell-1}{\ell}^k
 \leqslant
 \left(\sum_{m\geqslant1} \ee^{-(m-1)v/k}\binom{m+\ell-1}{\ell}\right)^k
 =(1-\ee^{-v/k})^{-k(\ell+1)} .
\]
With $v=u$ this last quantity is bounded in the given range upon
increasing $A_k$, and the term $m=1$ supplies the lower bound.

For each integer $\lceil40\pi k\rceil\leqslant y\leqslant
\lfloor A_k\log(2\ell)\rfloor$, apply the $(k-1)$st forward difference
with step $2\pi\ii$ to \eqref{eq:local-series} at $y$. The exponentials
are periodic under this step and the leading coefficient of every
$B_m$ is $1/(k-1)!$. Thus
\[
 \left|\sum_{j=0}^{k-1}(-1)^{k-1-j}\binom{k-1}{j}
  \ee^y L(y+2\pi\ii j)\right|
 =(2\pi)^{k-1}\sum_{m\geqslant1}\ee^{-(m-1)y}
     \binom{m+\ell-1}{\ell}^k\geqslant(2\pi)^{k-1}.
\]
One sample $u_0=y+2\pi\ii j$ therefore satisfies
$|\ee^{u_0}L(u_0)|\geqslant\pi^{k-1}$.
On the disk of radius $20\pi k$ about this point, the preceding
bounds give
\[
 \log\max |\ee^u L(u)|\leqslant C k\ell \ee^{-y/k}+O_k(\log(2\ell)).
\]
Here $C$ is absolute. The binomial-series majorant contributes at
most $-k(\ell+1)\log(1-\ee^{20\pi-y/k})\ll k\ell \ee^{-y/k}$.
The bound on the polynomials $B_m$ on these disks contributes
$O_k(\log(2\ell))$ to the logarithm, uniformly in $m$.
The large disk lies in $\Re u>0$, and the disk of half its radius
contains $[y,y+1]$ since $j<k$. Jensen's formula at $u_0$ bounds
the number $n_y$ of real zeros in this interval, counted with
multiplicity, by
\[
 \begin{aligned}
 n_y\log 2
 &\leqslant \log\max_{|u-u_0|\leqslant20\pi k}|\ee^u L(u)|
                -\log|\ee^{u_0}L(u_0)|\\
 &\leqslant O(k\ell \ee^{-y/k})+O_k(\log(2\ell)).
 \end{aligned}
\]
Multiply by $y+1$ and sum over these integers. The first terms cost
$O(k^3\ell)$ because
$\sum_{y\geqslant0}(y+1)\ee^{-y/k}=(1-\ee^{-1/k})^{-2}\ll k^2$.
The other terms cost $O_k(\log^3(2\ell))$. The initial interval
has length $O(k)$ and contains $O(k^2\ell)$ zeros by the first
part of \eqref{eq:local-zeros}. Formula \eqref{eq:local-tail}
excludes later zeros.
\end{proof}

\subsection{Interpolation by sparse powers}

We include a proof of the real exponential determinant estimate needed
for the sparse powers. For strictly increasing real vectors
$\lambda,z$ of length $m$, let
\[
 V(z)=\prod_{i<j}(z_j-z_i),\qquad
 D(\lambda,z)=\frac{\det(\ee^{\lambda_i z_j})_{i,j=1}^m}
                        {V(\lambda)V(z)} .
\]
It is positive and has an integral representation
$D(\lambda,z)=\int \ee^{\sum_i\lambda_i w_i}\,d\mu_z(w)$ with a finite
positive measure independent of $\lambda$ and supported where
\begin{equation}\label{eq:local-interlace}
 \max_i|w_i|\leqslant\max_i|z_i|,\qquad
 \sum_i(w_i)_\pm\leqslant\sum_i(z_i)_\pm,
 \quad t_\pm=\max(\pm t,0).
\end{equation}
For $m=1$ take $w_1=z_1$. For the induction step use
\[
 D(\lambda,z)=
 \int_{z_1<y_1<z_2<\cdots<y_{m-1}<z_m}
    \ee^{\lambda_m(\sum_i z_i-\sum_i y_i)}
    D((\lambda_i)_{i<m},y)\frac{V(y)}{V(z)}\,dy .
\]
To verify the recursion, integrate the columns of the smaller
determinant over the independent intervals $(z_j,z_{j+1})$ after
absorbing $\ee^{-\lambda_m\sum_i y_i}$. The resulting entries are
\[
 \frac{\ee^{(\lambda_i-\lambda_m)z_{j+1}}
       -\ee^{(\lambda_i-\lambda_m)z_j}}{\lambda_i-\lambda_m}
 \qquad (i,j<m).
\]
Factor $\ee^{\lambda_m z_j}$ from column $j$ of the original
determinant, then subtract successive columns from right to left.
Expansion along the last row gives the same differences, with sign
$(-1)^{m-1}$, canceled by the denominator signs. The remaining
factors $\prod_{i<m}(\lambda_m-\lambda_i)$ complete $V(\lambda)$.

Take $w_m=\sum_i z_i-\sum_i y_i\in[z_1,z_m]$.
Interlacing gives $\sum_i(z_i)_\pm-\sum_i(y_i)_\pm\geqslant0$.
Their difference is $w_m$, so these two quantities dominate
$(w_m)_+$ and $(w_m)_-$ respectively. Induction now gives
\eqref{eq:local-interlace}.
For clarity, iterating the integral leaves the factor $1/V(z)$
since all intermediate Vandermonde factors cancel. The remaining
integration is over a bounded open set of strictly interlacing
arrays of positive volume. Its image under the successive row-sum
differences, with this factor, gives the asserted finite positive
measure. In particular, for two admissible exponent lists
$\lambda,\lambda'$ the ratio $D(\lambda',z)/D(\lambda,z)$ lies
between the infimum and the supremum of
$\exp(\sum_i(\lambda'_i-\lambda_i)w_i)$ on the same support.

\begin{lemma}[Interpolation and comparison]\label{lem:local-interpolation}
Let $s$ distinct positive nodes have logarithms $z_1<\cdots<z_s$
satisfying
\[
 s=O(k^2\ell),\qquad Q\sum_i|z_i|=O(k^3\ell)+O_k(\log^3(2\ell)),\qquad
 \max_i|z_i|=O_k(\log(2\ell)/Q).
\]
Fix the implied constants in these hypotheses, with the two
unsubscripted constants absolute. The estimates below are uniform
over all such nodes. For $s=0$ the node conditions are vacuous.
For $j+s\leqslant N$ put $\alpha_h=a_{j+h}-a_j$ for $0\leqslant h\leqslant s$.
There is a unique real polynomial $R_j$ with constant term one,
supported on the exponents $\alpha_h$ and vanishing at the $s$ nodes.
There are no other positive zeros, and the sign changes at each node.
The estimates \eqref{eq:local-height} and \eqref{eq:local-coeff}
below hold, and consecutive interpolants satisfy \eqref{eq:local-comp}.
\end{lemma}
\begin{proof}
When $s=0$ we take $R_j=1$. For $s>0$ the positivity of $D$
makes the interpolation system invertible. For $x>0$, adjoining a column
and expanding along it we obtain
\begin{equation}\label{eq:local-extra}
 x^{a_j}R_j(x)=
 \frac{\det\big[x^{a_{j+h}}\ \, (\ee^{a_{j+h}z_i})_{1\leqslant i\leqslant s}\big]_{0\leqslant h\leqslant s}}
      {\det(\ee^{a_{j+h}z_i})_{1\leqslant h,i\leqslant s}}.
\end{equation}
Sorting $\log x,z_1,\ldots,z_s$ in the numerator shows that the
determinant is nonzero off the nodes. Each time $x$ crosses a node
one transposition changes its sign. Hence the signs of $R_j$ agree
for all $j$ at each fixed $x>0$ off the nodes.

Uniformly over these choices,
\begin{align}
 \log\|R_j\|_1 &\leqslant O(k^3\ell)+O_{Q,k}(\log^3(2\ell)),
 \label{eq:local-height}\\
 |[X^{\alpha_h}]R_j|&\leqslant (2\ell)^{O_{Q,k}(\alpha_h)}
                 \qquad(1\leqslant h\leqslant s).
 \label{eq:local-coeff}
\end{align}
Indeed the coefficient is a ratio of minors from
\eqref{eq:local-extra}. The ordered lists of exponents in those
minors differ only in the first $h$ positions and by at most $Q$ in
each. Hence the ratio of their $D$ factors is at most
$\exp(Q\sum_i|z_i|)$ and also at most $\exp(Qh\max_i|z_i|)$.
Their Vandermonde ratio is
\[
              \prod_{1\leqslant l\leqslant s,\ l\ne h}
                    \frac{\alpha_l}{|\alpha_l-\alpha_h|}.
\]
For the first bound use $\alpha_l=Ql/b+O(Q)$ and
$|\alpha_l-\alpha_h|=Q|l-h|/b+O(Q)$, with absolute error at most
$Q$ in both formulas by periodicity. Indeed the unrestricted
increasing list has $a_{j+b}=a_j+Q$ and the finite list is a
consecutive segment of it. Away from $|l-h|\leqslant2b$
and $l\leqslant2b$, each factor is at most $4l/|l-h|$.
Relative to $l/|l-h|$ the exceptional ratios are at most $Q$ by
$\alpha_l\leqslant Ql$ and $|\alpha_l-\alpha_h|\geqslant |l-h|$.
The product of $l/|l-h|$ is $\binom{s}{h}$.
There are at most $6b$ exceptional factors. Including the constant
coefficient and summing over $h$, we obtain
\[
 \|R_j\|_1\leqslant 8^s Q^{6b}\exp\left(Q\sum_i|z_i|\right).
\]
Here $b\leqslant Q$, so the term $6b\log Q$ is independent of
$\ell$ at fixed $Q$. This proves \eqref{eq:local-height}.
For \eqref{eq:local-coeff}, each factor with $l<h$ is at most $Qs$,
and each with $l>h$ at most $1+\alpha_h/(l-h)$. Thus
\[
 |[X^{\alpha_h}]R_j|\leqslant
 (Qs)^{h-1}\exp\bigl(Qh\max_i|z_i|+\alpha_h(1+\log s)\bigr).
\]
Now $h\leqslant\alpha_h$ and $s=O(k^2\ell)$ give the desired bound.

Finally if $j+s<N$, we have for $x>0$
\begin{equation}\label{eq:local-comp}
 x^{a_{j+1}}|R_{j+1}(x)|
 \geqslant \ee^{-O(k^3\ell)-O_{Q,k}(\log^3(2\ell))}
       \min(1,x^Q)\,x^{a_j}|R_j(x)|.
\end{equation}
For $s=0$ this follows from $a_{j+1}-a_j\leqslant Q$. At a node
both sides vanish. For $s>0$ and $x$ off the nodes, compare
\eqref{eq:local-extra} at the two indices, sorting $\log x$ together
with the node logarithms in both numerators. The increments
of all exponents lie in $[1,Q]$. For the numerator, the negative
parts in \eqref{eq:local-interlace} give a lower bound
$\exp(-Q\sum_i|z_i|-Q(\log x)_-)$ for the ratio of the $D$ factors.
For the denominator, the positive parts give an upper bound
$\exp(Q\sum_i|z_i|)$. The remaining ratio equals
\[
      \prod_{h=1}^{s}
        \frac{a_{j+1+h}-a_{j+1}}{a_{j+h}-a_j}
       \geqslant 3^{-s}Q^{-2b}.
\]
Indeed for $h>2b$ the factor is at least
$(h-b)/(h+b)>1/3$, and otherwise it is at least $1/Q$.
Consequently the factor multiplying $x^{a_j}|R_j(x)|$ can be taken
to be $3^{-s}Q^{-2b}\exp(-2Q\sum_i|z_i|)\min(1,x^Q)$.
The term $2b\log Q$ is bounded at fixed $Q$, proving
\eqref{eq:local-comp}.
\end{proof}

\subsection{Positive combinations and passage across a threshold}

\begin{proof}[Proof of Theorem~\ref{thm:local-crossing}]
Write $\lambda_j=a_j+2i_0\geqslant0$, $\eta=(-1)^{k-1+k\ell}$ and
$C_*=C_Q Q^{k\ell-k}$. The Laplace representation and integration
by parts give
\begin{equation}\label{eq:local-moment}
 \frac{(-1)^{k\ell}}{C_*}F(X^{a_j}P^2)
 =\int_0^\infty L(u)
   \left[x^{\lambda_j}P_0(x)^2+
     \eta x^{T-\lambda_j}P_0(1/x)^2\right]du,
 \qquad x=\ee^{-u/Q}.
\end{equation}
Indeed $K(s)=Q^{-k}\int_0^\infty \ee^{-su/Q}f_k(u)\,du$.
Let $\mathcal T=\prod_{i=0}^{\ell-1}(-\partial_u-i)^k$.
Then $\mathcal T \ee^{-su/Q}=\prod_i(s/Q-i)^k \ee^{-su/Q}$, so
multiplication by $W(s)$ supplies $C_Q Q^{k\ell}/(\ell!)^k$
times this operator. For the reflected term apply it to
$\ee^{-(T-s)u/Q}$ and use $W(s)=(-1)^{k\ell}W(T-s)$.
Sum in $s$ before integrating by parts. Both exponential
polynomials in the brackets in \eqref{eq:local-moment} vanish at
$u=0$ to order at least $k\ell$ by the zero of $P$ at $1$.
All derivatives of orders below $k\ell$ therefore vanish there.
At infinity the exponential polynomials and all their derivatives
are bounded because all exponents of $X^{a_j}P^2$ lie in $[0,T]$.
The derivatives of $f_k$ decay exponentially, so no boundary term
survives. Moving $\mathcal T$ to $f_k$ now gives
$\prod_i(\partial_u-i)^k f_k=(-1)^{k\ell}(\ell!)^k L$.

Use the nodes $\ee^{\pm u_i/Q}$ at the distinct positive sign changes
$u_i$ of $L$, adding $1$ if $\eta=-1$. Their number $s_0$ satisfies
$s_0\leqslant 2(k(k\ell+2)-1)+1$ and depends only on $k,\ell$.
The logarithms of the nodes satisfy $Q\sum_i|z_i|=2\sum_i u_i$
and $Q\max_i|z_i|\leqslant A_k\log(2\ell)$ when the list is nonempty.
Thus \eqref{eq:local-zeros} and \eqref{eq:local-tail} give all three
node bounds. Assuming $N\geqslant s_0$, form $R_j$ by
Lemma~\ref{lem:local-interpolation}.
For $x\in(0,1)$ the factors
$L(u)R_j(x)$ and $\eta L(u)R_j(1/x)$ are nonnegative. Indeed
$L$ is positive for large $u$, $R_j(0)=1$, the sign changes in
$(0,1)$ coincide, and passage from $x$ to $1/x$ reverses sign
exactly when the node $1$ occurs, since reciprocal pairs give
an even number of intervening nodes. Consequently the real linear combination
\[
 J_j=\frac{(-1)^{k\ell}}{C_*}
     \sum_{h=0}^{s_0} [X^{a_{j+h}-a_j}]R_j(X)\,
                F(X^{a_{j+h}}P^2)
\]
equals
\begin{equation}\label{eq:local-positive}
 \int_0^\infty |L(u)|\left[
 x^{\lambda_j}|R_j(x)|P_0(x)^2
 +x^{T-\lambda_j}|R_j(1/x)|P_0(1/x)^2\right]du .
\end{equation}
This integral is strictly positive, since $L$ is positive on a tail
and the nonzero polynomials have only finitely many positive zeros.
These real combinations are used only for size estimates. We apply
the arithmetic argument to individual forms.

By \eqref{eq:local-comp} the second summand in
\eqref{eq:local-positive} at $j+1$ is at least
$\ee^{-O(k^3\ell)-O_{Q,k}(\log^3(2\ell))}$ times the corresponding summand at $j$.
Here we apply \eqref{eq:local-comp} at $1/x$ and multiply by the
common factor $x^{T-2i_0}$. For the first summand the comparison
at $x$ introduces an additional factor $x^Q$.
We show that this factor costs at most a polynomial in $\ell$
in the integral. Take $\rho=(2\ell)^{-B_{Q,k}}$, where
$B_{Q,k}\geqslant A_k/Q$ exceeds the implied exponent constant
in \eqref{eq:local-coeff} by at least two. On $[\rho,1]$ use
$x^Q\geqslant\rho^Q$. For $0<x\leqslant\rho$ the positive
exponents are distinct integers, so
\[
 |R_j(x)-1|\leqslant\sum_{n\geqslant1}(2\ell)^{-2n}<1/2.
\]
Also $-Q\log x\geqslant A_k\log(2\ell)$, so \eqref{eq:local-tail}
gives $|L(-Q\log x)|\asymp_{Q,k} x^Q|\log x|^{k-1}$.
Define
\[
 I(h)=\int_0^\rho x^{h+Q-1}|\log x|^{k-1}P_0(x)^2\,dx
                    \qquad(h\geqslant0).
\]
For $h\geqslant0$ one has $I(h+Q)/I(h)\geqslant I(Q)/I(0)$.
Indeed put $d\mu(x)=x^{Q-1}|\log x|^{k-1}P_0(x)^2\,dx$ on $(0,\rho)$.
The identity
\[
 I(h+Q)I(0)-I(h)I(Q)
 =\frac12\iint (x^h-y^h)(x^Q-y^Q)\,d\mu(x)\,d\mu(y)\geqslant0
\]
uses only monotonicity, and $P_0\ne0$ makes the denominators positive.
For each $0\leqslant h\leqslant Q$ we have
\begin{equation}\label{eq:local-endpoint}
 (2\ell)^{-O_{Q,k}(1)}\|P_0\|_{[0,\rho]}^2
 \leqslant I(h)\ll_{Q,k}\|P_0\|_{[0,\rho]}^2 ,
\end{equation}
where the norm is the supremum on the indicated interval. In fact
\[
 I(h)\leqslant\|P_0\|_{[0,\rho]}^2
 \int_0^1 x^{Q-1}|\log x|^{k-1}\,dx
 =\frac{(k-1)!}{Q^k}\|P_0\|_{[0,\rho]}^2 .
\]
We enlarged the interval only for the scalar weight.
For the lower bound Markov's polynomial inequality, rescaled from
$[-1,1]$, bounds the derivative by
$2d_0^2\|P_0\|_{[0,\rho]}/\rho$. Thus on an interval of length at least
$\rho/(8(d_0+1)^2)$ lying inside $[0,\rho]$, the modulus is at least half
the maximum. On its right half one has
$x\geqslant\rho/(16(d_0+1)^2)$ and $|\log x|\geqslant1$ for
large $\ell$. Setting $\gamma=\rho/(16(d_0+1)^2)$ gives
$I(h)\geqslant \tfrac14\gamma^{2Q}\|P_0\|_{[0,\rho]}^2$,
because the right half has length at least $\gamma$ and
$h+Q-1\leqslant2Q-1$. Since $d_0\leqslant T=Q(\ell-1)$ this
proves \eqref{eq:local-endpoint}. In particular
$I(Q)/I(0)\geqslant(2\ell)^{-O_{Q,k}(1)}$.
Under $du=-Q\,dx/x$ the first integral over $x\leqslant\rho$
is comparable to $I(\lambda_j)$, and after inserting $x^Q$ it is
comparable to $I(\lambda_j+Q)$, with constants depending only on
$Q,k$. Combining with the bound on $x\geqslant\rho$ gives
\[
 J_{j+1}\geqslant
  \ee^{-O(k^3\ell)-O_{Q,k}(\log^3(2\ell))}J_j .
\]
The first allowed shift is less than $-2i_0+Q$ by periodicity.
Thus $0\leqslant \lambda_0<Q$ and $\|P_0\|_{[0,\rho]}\geqslant
|P_0(0)|\geqslant1$ by integrality. The same small interval gives
$J_0\geqslant(2\ell)^{-O_{Q,k}(1)}$.

Since $C_*J_j\leqslant \|R_j\|_1 M_j$, the bound on $M_0$ follows.
For $j<N-s_0$, the constant term of $R_j$ is one. Thus the comparison of $J_j$
with $J_{j+1}$ and $C_*J_{j+1}\leqslant\|R_{j+1}\|_1M_{j+1}$ give
\[
 |F(X^{a_j}P^2)|
 \leqslant C_*J_j+\|R_j\|_1 M_{j+1}
 \leqslant \ee^{O(k^3\ell)+O_{Q,k}(\log^3(2\ell))}M_{j+1}.
\]
All other entries of the maximum at $j$ also occur at $j+1$.
This proves the comparison with a common choice of $\Delta_\ell$.
In the unrestricted list, $a_{j+b}=a_j+Q$ gives the width bound
by taking $\lceil s_0/b\rceil$ periods. Let $j_*$ be the first
index with $M_{j_*}\leqslant Y<M_0$. Then $j_*>0$ and
\[
 Y\geqslant M_{j_*}\geqslant\ee^{-\Delta_\ell} M_{j_*-1}
       >\ee^{-\Delta_\ell}Y.
\]
Any original shift attaining this maximum proves the last assertion.
\end{proof}

\paragraph{Upper estimate on an interior block.}
For use with small moments suppose $\deg P\leqslant d$, $\nu>1$,
and for every real $t\geqslant0$
\[
 |\ee^{-dz/2}P(\ee^z)|\leqslant C \ee^{-S+\nu d t/2}
                \qquad (z=\pm t).
\]
Put $t=u/Q$, so $x=\ee^{-t}$. The two terms in
\eqref{eq:local-moment} satisfy
\[
 \begin{aligned}
 x^{\lambda_i}P_0(x)^2
 &=x^{a_i}P(x)^2
 \leqslant C^2\exp\{-2S+((\nu-1)d-a_i)t\},\\
 x^{T-\lambda_i}P_0(1/x)^2
 &=x^{T-a_i}P(1/x)^2
 \leqslant C^2\exp\{-2S+((\nu+1)d-T+a_i)t\}.
 \end{aligned}
\]
If $(\nu-1)d\leqslant a_i\leqslant T-(\nu+1)d$, both coefficients
of $t$ are nonpositive. Hence
\[
       |F(X^{a_i}P^2)|
       \leqslant C_* C^2 \exp(-2S+O(k\ell\log(2k))+O_k(1))
\]
by \eqref{eq:local-upper}. This step uses only the real restriction of \eqref{eq:mom-analytic}.

\section{The local dimension estimate}\label{sec:local-arith}

\paragraph{Weight two.}
At $k=2$ there is a useful simplification. For $u\geqslant0$ one has
\[
 f_2(u)=\int_0^\infty\frac{dy}{(1+y)(1+\ee^u y)},\qquad
 \boxed{L(u)=\int_0^\infty
 \frac{(\ee^u y)^\ell}{(1+y)^{\ell+1}(1+\ee^u y)^{\ell+1}}\,dy>0.}
\]
The first identity follows by partial fractions and continuity at $u=0$.
Inside the first integral, $\partial_u$ acts on the second factor
as $y\partial_y$. One copy of $\prod_{i<\ell}(\partial_u-i)$
acts as $y^\ell\partial_y^\ell$ and gives
$(-1)^\ell\ell!(\ee^uy)^\ell/(1+\ee^uy)^{\ell+1}$.
Move the other copy to the first factor by $\ell$ integrations
by parts and use
\[
 \partial_y^\ell\left(\frac{y^\ell}{1+y}\right)
 =\frac{\ell!}{(1+y)^{\ell+1}}.
\]
Here differentiation under the integral is justified locally in $u$,
since each fixed derivative of the integrand is bounded by a
constant times $(1+y)^{-2}$. At zero the boundary terms vanish
by the factor $y^\ell$. At infinity the product with $r$ derivatives
on $y^\ell/(1+y)$ and $\ell-1-r$ on the other factor is
$O(y^{\ell-1-r})O(y^{-\ell+r})=O(y^{-1})$.
Here the reflected sign is $-1$. Thus the sole node is $1$,
$s_0=1$, and the sign-correcting polynomial is simply
$1-X^{a_{j+1}-a_j}$. In this case a single residue class of shifts
suffices.

\subsection{Integral forms with prescribed support}
Use the sets and cardinalities of Theorem~\ref{thm:local}, with
$r\geqslant2k\log Q$. Fix $0<a<\mu_0$ and $\delta,\eta_0>0$.
Choose $P$ as in Lemma~\ref{lem:moment} with the parameters
in \eqref{eq:params}. Then $2d_0\leqslant2d<T$ and $2\ord_1P>k\ell$.
We verify the remaining condition $N\geqslant s_0$ below before
applying Theorem~\ref{thm:local-crossing}.

We now take $C_Q$ as in \eqref{eq:grid}. For
$C(X)=X^{a_i}P(X)^2=\sum_s c_sX^s$, \eqref{eq:grid-tail} gives
\begin{align*}
 d_\ell^k F(C)&=p_i+\sum_{c\in E}A_{i,c}\xik{Q}{c},\\
 A_{i,c}&=d_\ell^k\sum_{s\equiv c\ (Q)}c_s W(s),\qquad
 p_i=-d_\ell^k\sum_s c_s W(s)(h_s+(-1)^{k-1} h_{T-s}).
\end{align*}
The support of $C$ modulo $Q$ lies in $\calA+\calA+\calB\subset E$.
By Lemma~\ref{lem:grid-clear}, $p_i$ and the entries of
$A_i=(A_{i,c})_{c\in E}$ are integers, and $k\log d_\ell=O(k\ell)$.

\subsection{Heights, values and the simultaneous exponent}
First let $d\to\infty$ at fixed $Q,k$, then let $Q\to\infty$
with $2\leqslant k\leqslant\log\log Q$. In these ordered limits
an error $o(H)$ is uniform in the sense that the supremum over
the admissible $k,\calA,\calB,E$ of its limiting upper absolute
ratio to $H$ as $d\to\infty$ tends to zero as $Q\to\infty$.
There are only finitely many such choices at each $Q$.

By \eqref{eq:params}, $k\ell\log Q/H\to 2+2\eta_0/\nu$ at fixed $Q$.
Thus $k\log d_\ell=O(k\ell)=o(H)$ and
$\log C_Q\leqslant k\ell\mathcal P_Q+\log Q=o(H)$ in the ordered
limits. Since $h_s\leqslant\zeta(k)\leqslant2$,
$\sum_s|c_s|\leqslant\|P\|_1^2$ and $|s-Qj|<Q\ell$, we have
\[
 \begin{aligned}
 \max\{|p_i|,\|A_i\|_1\}
 &\leqslant 4d_\ell^k\|P\|_1^2 C_Q(\ee Q)^{k\ell}\\
 &\leqslant \exp\{2(1+\delta)H+k\ell\log Q+o(H)\}.
 \end{aligned}
\]
The interior interval
\[
       (\nu-1)d\leqslant a_i\leqslant T-(\nu+1)d
\]
has length at least $2\eta_0d$ and lies in $[-2i_0,T-2\deg P]$.
Use the unrestricted periodic list of allowed shifts. Its first
point at or above the left endpoint lies at distance less than $Q$.
The next $s_0$ steps span at most $Q\lceil s_0/b\rceil$ by periodicity.
By $s_0\leqslant 2k(k\ell+2)$ and
$\ell\leqslant2(\nu+\eta_0)d/Q+2$ we obtain
\[
 \frac{Q(1+\lceil s_0/b\rceil)}d
 \leqslant \frac{4(\nu+\eta_0)k^2}{b}
   +\left(2+\frac{4k^2+4k}{b}\right)\frac{Q}{d}.
\]
In the range of Theorem~\ref{thm:local}, $k^2/b\leqslant
1/(\log\log Q)^2$, so the right side is less than $2\eta_0$ for
large $Q$ and then large $d$. For the separate case $k=2$, $b=1$,
use $s_0=1$ directly. The left side is then $2Q/d<2\eta_0$ for large
$d$. In either case the interval contains a block of $s_0+1$
shifts, so $N\geqslant s_0$.
Applying the interior estimate from Section~\ref{sec:local-shifts}
to every entry in this block gives
\[
 d_\ell^kM_j\leqslant \exp\{-2S+k\ell\log Q+o(H)\}.
\]
Here $k\ell\log(2k)=o(H)$. On the other hand
$d_\ell^kM_0>1$ for large $Q$, then large $d$, since its logarithm
is at least $(k\ell-k)\log Q-\Delta_\ell$ by
Theorem~\ref{thm:local-crossing}. More precisely,
\[
 \limsup_{d\to\infty}\frac{\Delta_\ell}{H}
 \leqslant \frac{2C(\nu+\eta_0)}{\nu}\frac{k^2}{\log Q}.
\]
The term $C_{Q,k}\log^3(2\ell)/H$ disappears at fixed $Q,k$.
The displayed bound tends uniformly to zero since
$k^2/\log Q\leqslant(\log\log Q)^2/\log Q$. In particular this
loss is smaller than $(k\ell-k)\log Q$ in the indicated range,
as used for the initial block.

\begin{proof}[Completion of Theorem~\ref{thm:local}]
Fix $\theta>0$. For all sufficiently large $Q$ and then all
sufficiently large $d$, we may take
\[
 B_0=4+2\delta+2\eta_0/\nu+\theta,\qquad
 A_0=2\sqrt{\frac{2ar}{\nu k\log Q}}-B_0
\]
as a height exponent for every row and a decay exponent for the
interior block, respectively, both per unit of $H$. Indeed,
$S/H=\sqrt{2ar/(\nu k\log Q)}-1-\delta$ and
$k\ell\log Q/H\to 2+2\eta_0/\nu$ at fixed $Q$.
The loss $\Delta_\ell$ is at most $\theta H$.

Suppose $A_0>0$. The constants $A_0,B_0$ are independent of $d$.
For each sufficiently large positive integer $t$ take
\[
 d=\left\lceil\frac{Q\log(2t)}{A_0\nu k\log Q}\right\rceil ,
 \qquad
 0\leqslant H-\frac{\log(2t)}{A_0}<\frac{\nu k\log Q}{Q}.
\]
At fixed $Q,k,\calA,\calB$ this $d$ tends to infinity. The polynomial
and block estimates hold for every sufficiently large $d$.
Apply Theorem~\ref{thm:local-crossing} with threshold $1/(2td_\ell^k)$.
We have $d_\ell^k M_0>1$, whereas on an interior block
$d_\ell^k M_j\leqslant \ee^{-A_0H}\leqslant1/(2t)$.
The shift selected at the first crossing need not be in the interior
block. Its height is still controlled by the bound for all rows.
Thus $L_i=d_\ell^k F(X^{a_i}P^2)=p_i+A_i\cdot\xilist{Q}{E}$ satisfies
\[
 \frac{\ee^{-\theta H}}{2t}<|L_i|\leqslant\frac1{2t},
 \qquad \|A_i\|_1\leqslant \ee^{B_0H}.
\]
If $w$ is a nearest integer vector to $t\xilist{Q}{E}$, then $|tL_i|\leqslant1/2$
and $tp_i+A_i\cdot w\in\Z$. Hence
\[
 \tfrac12 \ee^{-\theta H}<|tL_i|
 =d_\Z(tL_i)\leqslant |tL_i-(tp_i+A_i\cdot w)|
 \leqslant\|A_i\|_1\,d_\Z(t\xilist{Q}{E}).
\]
It follows that
\[
 d_\Z(t\xilist{Q}{E})\geqslant \tfrac12 \ee^{-(B_0+\theta)H},\qquad
 \frac1{\omega(\xilist{Q}{E})}\geqslant\frac{A_0}{B_0+\theta}.
\]
Indeed the first estimate holds for every sufficiently large $t$,
with $H=\log(2t)/A_0+O_{Q,k}(1)$, so
$\omega(\xilist{Q}{E})\leqslant(B_0+\theta)/A_0$.
If $A_0\leqslant0$, the lower bound for $1/\omega$ holds trivially
without choosing $d$ in terms of $t$. In both cases,
\[
 \begin{aligned}
 \left(1+\frac{1}{\omega(\xilist{Q}{E})}\right)\sqrt{\frac{k\log Q}{r}}
 &\geqslant\frac{A_0+B_0+\theta}{B_0+\theta}\sqrt{\frac{k\log Q}{r}}
 \geqslant\frac{2\sqrt{2a/\nu}}{B_0+\theta}.
 \end{aligned}
\]
Take the lower limit as $Q\to\infty$, then let
$\delta,\eta_0,\theta\downarrow0$ and $a\uparrow\mu_0$.
The right side tends to $c_*$. For $r<2k\log Q$ the left side
already exceeds $1/\sqrt2>c_*$.

The dimension inequality now follows from \eqref{eq:dir-dim}.
\end{proof}

\section{Counting values outside a rational subspace}
\label{sec:counting}

Theorem~\ref{thm:local} measures dimension on a sumset
$\calA+\calA+\calB$. When the exceptional set is small, we
construct such a sumset inside the units on which the values
belong to the proposed subspace.
The two copies of $\calA$ lead to a graph on residues. A sparse
sample allows us to apply Shearer's bound and gain a factor of
$\log\log q$. Throughout this section $L=\log q$ and the ambient
additive group is $\Z/q\Z$.

\subsection{Two elementary estimates}

We include the proof of Shearer's bound~\cite{Shearer} to keep track
of the leading constant and the dependence on the average degree.

\begin{lemma}\label{lem:shearer}
A simple triangle-free graph on $n>0$ vertices of average degree $d$
has an independent set of cardinality at least $nf(d)$, where
\[
 f(x)=\int_0^1\frac{1-t}{1-t+xt}\,dt
     =\frac{x\log x-x+1}{(x-1)^2}\qquad(x>0,\ x\ne1),
\]
with $f(0)=1$ and $f(1)=1/2$ by continuity.
In particular, $f(x)\sim(\log x)/x$ as $x\to\infty$.
\end{lemma}
\begin{proof}
The integral shows that $f$ is convex and decreasing. Differentiation
gives $(x+1)f(x)+(x^2-x)f'(x)=1$ for $x>0$. We induct on $n$,
the case $d=0$ being immediate. For a vertex $v$,
delete $v$ and all its neighbours. The remaining numbers of vertices
and edges are
\[
 n_v=n-1-\deg(v),\qquad e_v=nd/2-\sum_{w\sim v}\deg(w),
\]
since no two neighbours of $v$ are adjacent. We can adjoin $v$ to
an independent set of the remaining graph. By induction and the
supporting line to $f$ at $d$, the independence number of the
original graph is at least
\[
 1+n_v f(d)+f'(d)(2e_v-n_vd).
\]
This also holds for $n_v=0$, when $e_v=0$. The mean of $n_v$
is $n-1-d$. Each $\deg(w)$ occurs $\deg(w)$ times in the double
sum over adjacent vertices. By Cauchy--Schwarz the mean of
$2e_v-n_vd$ is $d+d^2-2\sum_v\deg(v)^2/n\leqslant d-d^2$.
As $f'(d)\leqslant0$, the resulting bound is at least
$1+(n-1-d)f(d)+(d-d^2)f'(d)=nf(d)$.
\end{proof}

\begin{lemma}\label{lem:divisor}
For every sufficiently large $q$ there is a divisor $N\mid q$
with $N\geqslant L^2/100$ such that at most two primes dividing
$q$ fail to divide $g=q/N$, and any such prime exceeds $L/10$.
\end{lemma}
\begin{proof}
Write $R=\prod_{p\mid q}p$. If $q/R\geqslant L^2$, take $N=q/R$.
Otherwise, if a prime divisor $p$ of $q$ satisfies
$p\geqslant L^2$, take $N=p$. In the remaining case $R>q/L^2$
and all prime divisors are less than $L^2$. The elementary bound
$\sum_{p\leqslant y}\log p\leqslant4y\log 2$ for $y\geqslant2$
was proved in Lemma~\ref{lem:grid-clear}.
If at most one prime divisor exceeded $L/10$, this would give
\[
 \log R\leqslant(4\log 2)L/10+2\log L<L-2\log L,
\]
a contradiction. Take $N$ to be the product of two distinct
prime divisors exceeding $L/10$.
\end{proof}

\subsection{Extracting a sumset of units}

\begin{lemma}\label{lem:extract}
Let $\mathcal D\subset(\Z/q\Z)^\times$, set
$\delta=|\mathcal D|/\varphi(q)$, and suppose
$\delta=O((\log L)/L)$ as $q\to\infty$. There are subsets
$\calA,\calB\subset\Z/q\Z$ satisfying
\begin{align*}
 \calA+\calA+\calB&\subset (\Z/q\Z)^\times\setminus\mathcal D,\\
 |\calB|&=\lceil(\log L)^4\rceil,\\
 |\calA|&\geqslant
  \left(\frac14-o(1)\right)
   \frac{\log L}{\delta+1/(L\log L)}.
\end{align*}
The error is uniform for a fixed implied constant in the hypothesis.
\end{lemma}
\begin{proof}
\emph{Keeping all sums coprime to $q$.}
Take $N,g$ from Lemma~\ref{lem:divisor} and put $H=g\Z/q\Z$,
a cyclic group of order $N$. Let $\mathcal P$ be the set of primes
dividing $q$ but not $g$. Choose $c$ with $c\equiv1\pmod g$ and
$c\equiv g\pmod p$ for each $p\in\mathcal P$ by the Chinese
remainder theorem. Put
\[
 b=\lceil(\log L)^4\rceil,\qquad
 C=\{jg:0\leqslant j<b^2\},\qquad
 P=\{jg:0\leqslant j<b\},\qquad T_0=2b^2+b.
\]
Since $T_0=o(L)$ and $N\geqslant L^2/100$, we have $b^2<N$
for large $q$. Thus $|C|=b^2$, $|P|=b$ and $|C+C+P|\leqslant T_0$.
Take
\[
 W=\{jg\in H:0\leqslant(j\bmod p)<(p-T_0)/2
                 \text{ for every }p\in\mathcal P\},
\]
with least nonnegative residues. The conditions are well defined
since every $p\in\mathcal P$ divides $N$. There are at most two
such primes, each exceeding $L/10$. The Chinese remainder theorem
and $T_0=o(L)$ give
\[
 n=|W|=N\prod_{p\in\mathcal P}
 \frac{\lceil(p-T_0)/2\rceil}{p}\geqslant(1/4-o(1))N.
\]
We have
\[
 c+W+W+C+C+P\subset (\Z/q\Z)^\times.
\]
The sum is $1$ modulo every prime dividing $g$. For
$p\in\mathcal P$, reduce the two indices from $W$ to their least
nonnegative residues modulo $p$. Their sum is less than $p-T_0$.
After factoring out the unit $g\bmod p$, the contribution of
$c+C+C+P$ lies between $1$ and $1+2(b^2-1)+(b-1)=T_0-2$.
The total after factoring out $g$ thus lies strictly between $0$ and $p$.

\emph{Controlling both the edges and the forbidden sums.}
For $v$ chosen uniformly from $(\Z/q\Z)^\times$ put
\[
 D_v=\{x\in H:v(c+x)\in\mathcal D\},
 \qquad S_v=\{d-t:d\in D_v,\ t\in C+C+P\}.
\]
Each unit $c+x$ has uniform image under multiplication by $v$,
and nonunits never contribute to $D_v$. Hence
$\mathbb E|D_v|\leqslant\delta N$.
For each ordered pair $(x,y)\in W^2$ the union bound gives
$\Pr(x+y\in S_v)\leqslant T_0\delta$ by taking the union over
the at most $T_0$ elements of $C+C+P$. Write
$e_v=\#\{(x,y)\in W^2:x+y\in S_v\}$, including diagonal pairs.
Set
\[
 \varepsilon=\delta+\frac1{L\log L},\qquad
 \rho=T_0\varepsilon,\qquad u=\log(1/\rho).
\]
Since $b=\lceil(\log L)^4\rceil$ and
$1/(L\log L)\leqslant\varepsilon\ll(\log L)/L$,
\[
 \frac{(\log L)^7}{L}\ll\rho\ll\frac{(\log L)^9}{L},
 \qquad u=\log L+O(\log\log L).
\]
In particular $\rho\to0$. Since $\mathbb E e_v\leqslant
T_0\delta n^2$ and $\mathbb E|D_v|\leqslant\delta N$, averaging the
following sum gives a single $v$ such that
\[
 \frac{e_v}{n^2}+\frac{T_0|D_v|}{Nu}
       \leqslant(1+1/u)\rho .
\]
For this choice of $v$ we have
\[
 e_v\leqslant(1+o(1))\rho n^2,\qquad
 |S_v|\leqslant T_0|D_v|\leqslant(1+u)\rho N=O(u\rho n).
\]

\emph{Removing triangles and intersecting translates.}
Delete all $x\in W$ with $2x\in S_v$. At most $2|S_v|=o(n)$
vertices are lost because doubling on $H$ has kernel of size at
most two. On the remaining vertices join distinct $x,y$ if
$x+y\in S_v$. The graph has at most $e_v/2$ edges and at most
$2|S_v|^3$ triangles. Indeed, the three sums $x+y,y+z,z+x$
determine $2x$. Each of at most two choices for $x$ then fixes
$y$ and $z$.

Set $s=\rho^{-3/2}/u^3$ and keep each remaining vertex independently
with probability $s/n$. Here $s\to\infty$, and
\[
 \frac{b^2s}{n}
   \ll\frac{(\log L)^{3/2}}{b\sqrt L\,u^3}=o(1/u),
\]
by $\rho\geqslant2b^2/(L\log L)$ and $n\gg L^2$. In particular
$s/n<1$ for large $q$.
The sampled vertex count has mean at least $(1-2|S_v|/n)s$ and
variance at most $s$. The expected number of surviving triangles is
at most
\[
 2|S_v|^3(s/n)^3=O\bigl(u^3\rho^3s^3\bigr)=O(s/u^3).
\]
Two distinct vertices have intersecting translates by $C$ only if
their difference belongs to $C-C$, a set of size less than $2b^2$.
The expected number of such sampled pairs is at most
$2b^2s^2/n=o(s/u)$.

By Chebyshev's inequality the sampled vertex count is at least
$(1-2|S_v|/n)s-s^{3/4}$ except with probability at most $s^{-1/2}$.
By Markov's inequality the numbers of sampled triangles and
intersecting pairs are both at most $s/u$ except with probability
$O(u^{-2})+o(1)$. Condition on these three inequalities holding
simultaneously, an event of probability $1-o(1)$.

Before removing triangles and intersecting pairs from the sample,
the unconditional expected edge count is at most
$e_v(s/n)^2/2\leqslant(1+o(1))\rho s^2/2$. Nonnegativity bounds
the conditional expectation by this quantity divided by the
probability of the event.
Thus there is a sample satisfying all three inequalities with at
most $(1+o(1))\rho s^2/2$ edges. Delete one vertex from each remaining
triangle and one endpoint from each remaining pair of intersecting
translates. At least
\[
 (1-2|S_v|/n)s-s^{3/4}-2s/u=(1-o(1))s
\]
vertices remain. Deleting vertices cannot add edges. The resulting
triangle-free graph has average degree at most
$\Delta=(1+o(1))\rho s$. Since $\rho s=\ee^{u/2}/u^3\to\infty$ and
$\log\Delta=u/2-3\log u+o(1)$, Lemma~\ref{lem:shearer} and
monotonicity of $f$ give an independent set $A_0$ with
\[
 |A_0|\geqslant(1-o(1))\frac{s\log\Delta}{\Delta}
     =\left(\frac12-o(1)\right)\frac{u}{\rho}.
\]

\emph{Recovering the size of the first summand.}
The preliminary deletion and independence give
$(A_0+A_0)\cap S_v=\varnothing$, including the diagonal sums.
The translates $x+C$ for $x\in A_0$ are pairwise disjoint.
Take
\[
 \calA=v(A_0+C),\qquad \calB=v(c+P).
\]
Every element of $\calA+\calA+\calB$ has the form $v(c+x)$ with
$x=y+t$, $y\in A_0+A_0$ and $t\in C+C+P$. Since $A_0\subset W$,
$c+x$ and hence $v(c+x)$ are units. If $v(c+x)\in\mathcal D$, then
$x\in D_v$, so $y=x-t\in S_v$, a contradiction.
Finally $|\calB|=b$ and
\[
 |\calA|=b^2|A_0|
 \geqslant\left(\frac12-o(1)\right)\frac{b^2 u}{T_0\varepsilon}
 =\left(\frac14-o(1)\right)\frac{\log L}{\varepsilon}.
\]
\end{proof}

\subsection{Proofs of the counting theorems}

\begin{proof}[Proof of Theorem~\ref{thm:escape}]
Fix $m\geqslant1$ and a $\Q$-vector space $U\subset\R$
containing $1$ of dimension at most $m$. Define
\[
 \mathcal D=\left\{a\in(\Z/q\Z)^\times:\zeta^-(k,a/q)\notin U\right\},\qquad
 \delta=|\mathcal D|/\varphi(q).
\]
By \eqref{eq:reflection}, membership in $\mathcal D$ is invariant
under $a\mapsto q-a$. Hence the count in the theorem is
$\delta\varphi(q)/2$. Since $U$ is a $\Q$-vector space, the same
exceptional set is obtained using $\xik{q}{a}=q^{-k}\zeta^-(k,a/q)$.
If $\delta>(\log L)/L$, the count already exceeds
$\varphi(q)\log L/(2L)$, which suffices. Otherwise apply
Lemma~\ref{lem:extract} to $\mathcal D$, obtaining $|\calA|\gg L$.
Apply Theorem~\ref{thm:local} with $Q=q$ and
$E=\calA+\calA+\calB$. All normalized values on $E$ lie in $U$.
Since $1\in U$, $\mathcal D_{k,q}(E)\leqslant m-1$.
Adding one to the local bound and using Lemma~\ref{lem:extract} gives
\[
 m\geqslant(c_*-o(1))\sqrt{\frac{|\calA|}{kL}},
 \qquad
 \delta+\frac1{L\log L}\geqslant
 \left(\frac{c_*^2}{4}-o(1)\right)\frac{\log L}{k m^2 L}.
\]
The second inequality follows by squaring the first and using the
lower bound for $|\calA|$ from Lemma~\ref{lem:extract}. For fixed $m$
the relative contribution of the added term is bounded by
\[
 \frac{1/(L\log L)}{(\log L)/(k m^2 L)}
 =\frac{k m^2}{(\log L)^2}\leqslant \frac{m^2}{\log L}=o(1).
\]
Multiply by $\varphi(q)/2$ to obtain the stated constant
$c_*^2/8$, uniformly for $2\leqslant k\leqslant\log L$.

If both $\zeta(k,a/q)$ and $\zeta(k,1-a/q)$ belonged to $U$,
so would $\zeta^-(k,a/q)$. Thus each counted pair gives at least one
individual Hurwitz value outside $U$. These pairs are disjoint
as $a$ ranges over $\mathcal I_q$.
\end{proof}

\begin{proof}[Proof of Theorem~\ref{thm:irr}]
Take $m=1$ and $U=\Q$ in Theorem~\ref{thm:escape}. Since
$\log L/k\geqslant1$ and $c_*^2/8>1/20$, the strict lower
bound follows for all sufficiently large $q$. For fixed $k$,
$\log L/k\to\infty$, proving the asserted divergence.
For $0<x<1/2$, differentiation gives
\[
 \frac{d}{dx}\zeta^-(k,x)
 =-k\bigl(\zeta(k+1,x)+(-1)^k\zeta(k+1,1-x)\bigr)<0.
\]
For even $k$ both terms in parentheses are positive. For odd $k$
the first series dominates the reflected series term by term, since
$x<1-x$. Thus the counted odd parts are distinct. The individual
Hurwitz values are also distinct since $\zeta(k,x)$ decreases
strictly for $0<x\leqslant1$.
\end{proof}

\subsection{Dependence on the weight}

Return to the parameters of Lemma~\ref{lem:rates}. Here $\delta$
is the fixed slack in the height estimate. With
$H=\nu k d\log Q/Q$, the exponents chosen there satisfy
\[
 \frac{A_*}{B_*}
 =\frac{\sqrt{2a}+o(1)}{2+\delta+o(1)}
   \sqrt{\frac{d}{H}},\qquad
 \sqrt{\frac dH}=\sqrt{\frac{Q}{\nu k\log Q}} .
\]
Only one-sided bounds on the actual heights and values enter
this calculation.
The rank argument of Lemma~\ref{lem:rank} is exact. The factor
$1/\sqrt k$ arises when comparing the moment bound with the cost
of the grid of multiplicity $k$. The count in Theorem~\ref{thm:irr}
contains a factor $1/k$ after squaring the local dimension estimate.
The additional $\log\log q$ comes from the size of the independent
set in Lemma~\ref{lem:extract}. It yields the absolute constant
$1/20$ on the stated range of weights. A lower bound for
$D_k(q)$ with an absolute positive constant multiplying
$\sqrt{q/\log q}$ for all fixed $k$ remains a separate question
for the analytic method.

The appendix treats linear independence by a different argument.
The exact dimension it gives does not by itself give the simultaneous
approximation estimate of Theorem~\ref{thm:main}.

\clearpage
\appendix
\section[The Chowla--Milnor conjecture via arithmetic tensor geometry]{The Chowla--Milnor
conjecture via\\arithmetic tensor geometry}\label{app:atg}
This appendix is independent of the estimates proved in the main
text. We use the notation of \cite[Definition~1.3]{LL} recalled in
Section~\ref{sec:intro}. The only input from arithmetic tensor
geometry is the Dirichlet theorem stated in Section~\ref{app:input}.

\begin{apptheorem}[Chowla--Milnor and joint independence at one denominator]\label{thm:cm}
Assume External input~\ref{in:dir} below. For every fixed integer
$q\geqslant3$ the indexed family
\[
 \{1\}\ \cup\
 \{\zeta(k,a/q): k\geqslant2,\ a\in(\Z/q\Z)^\times\}
\]
is linearly independent over $\Q$. In particular, at every $k\geqslant2$,
\[
 \dim_\Q V_k(q)=\varphi(q),\qquad
 V_k(q)=V_k^+(q)\oplus V_k^-(q),\qquad
 \dim_\Q V_k^\pm(q)=\varphi(q)/2 .
\]
\end{apptheorem}

The assertion for one weight gives the Chowla--Milnor conjecture
in the form of \cite[Conjecture~1.1]{LL}. Adjoining $1$ also rules
out a nonzero rational number in $V_k(q)$. Fixing the denominator
matters in the joint assertion because distribution relations occur
between different denominators.

\subsection{The external theorem from arithmetic tensor geometry}\label{app:input}
We extend Dirichlet characters by zero off the units of their
modulus. The primitive character modulo $1$ is identically one.
Its induction to modulus $q$ is the principal character, which is
one on the units and zero elsewhere.

\begin{inputthm}[Dirichlet values, {\cite[Section~4.3, Input~4.4]{Xiang}}]\label{in:dir}
Take a finite collection of distinct triples $(j,f,\psi)$ with
integers $j\geqslant2$, $f\geqslant1$ and a primitive Dirichlet
character $\psi$ of conductor $f$ satisfying $\psi(-1)=(-1)^{j-1}$.
Then the corresponding numbers
\[
 L(j,\psi)=\sum_{n=1}^\infty\frac{\psi(n)}{n^j}
\]
are algebraically independent over $\overline{\Q}(\pi)$.
\end{inputthm}

Xiang~\cite[Section~4]{Xiang} states the Dirichlet theorem of
arithmetic tensor geometry~\cite{ATG,ATGLean} over the field of
periods of the category generated by $1$-motives. By its definition
and \cite[Lemma~4.1]{Xiang}, this field contains both
$\overline{\Q}$ and $\pi$. Algebraic independence over it therefore
implies algebraic independence over $\overline{\Q}(\pi)$. Xiang
identifies the result with \texttt{DirichletOver.all} applied to
\texttt{DirichletOverOne.assembled}, with indices and ordinary series
given by \texttt{DLIndex}. We take this result as an external input.
Below we account for the change of conductor and treat the
complementary parity separately.

The full conductor range is essential to this argument. For
example, when $q=4$ and $k=2$, the odd part is
$\zeta^-(2,1/4)=16L(2,\chi_{-4})$ with
$\chi_{-4}(1)=1$ and $\chi_{-4}(3)=-1$. A result about odd Riemann
zeta values alone would supply only the conductor-one indices.

\subsection{Primitive characters and the odd subspace}\label{app:minus}
\begin{proposition}\label{prop:minus}
Under External input~\ref{in:dir}, for each fixed $q\geqslant3$
the family
\[
 \left\{\zeta^-\left(k,\frac aq\right)\,\middle|\,
      k\geqslant2,\ a\in\mathcal I_q\right\}
\]
is algebraically independent over $\overline{\Q}(\pi)$.
\end{proposition}
\begin{proof}
Fix $k\geqslant2$ and consider the Dirichlet characters $\chi$
modulo $q$ satisfying $\chi(-1)=(-1)^{k-1}$. There are
$\varphi(q)/2$ such characters. Indeed, $-1$ has order two in
$(\Z/q\Z)^\times$, so evaluation at $-1$ maps the character group
onto $\{\pm1\}$ by character separation, with fibres of equal size.

Write $\chi^*$ for the primitive character inducing $\chi$ and
$f_\chi\mid q$ for its conductor. By the Chinese remainder theorem,
each local character factors through a least prime power, allowing
exponent zero. The reduction maps on units are surjective, so the
character at each least exponent is unique. Their product gives
$\chi^*$, with conductor the product of these prime powers.
Removing the Euler factors at primes dividing $q$ but not $f_\chi$ gives
\begin{equation}
  L(k,\chi)=L(k,\chi^*)\!
  \prod_{\substack{p\mid q\\p\nmid f_\chi}}\left(1-\frac{\chi^*(p)}{p^k}\right).
  \label{eq:euler-atg}
\end{equation}
To see the formula directly, restrict the absolutely convergent series for $L(k,\chi^*)$
to integers coprime to $q$ by inclusion--exclusion. Restricting to multiples of $p$
extracts the factor $\chi^*(p)p^{-k}$ by complete multiplicativity. The parity is
unchanged. Each factor is algebraic and nonzero since $|\chi^*(p)p^{-k}|<1$.
A primitive character determines its induction to the fixed modulus $q$ uniquely. Thus
distinct $\chi$ give distinct primitive indices. For odd $k$ the principal character
contributes $\zeta(k)\prod_{p\mid q}(1-p^{-k})$. Multiplying the
variables by the nonzero algebraic Euler products in \eqref{eq:euler-atg}
is invertible over $\overline{\Q}$. External input~\ref{in:dir}
therefore gives algebraic independence over $\overline{\Q}(\pi)$
for the values on the left of \eqref{eq:euler-atg}.

By absolute convergence, pairing opposite units gives
\begin{equation}\label{eq:fourier-atg}
 q^k L(k,\chi)
 =\sum_{a\in(\Z/q\Z)^\times}\chi(a)\zeta\left(k,\frac aq\right)
 =\sum_{a\in\mathcal I_q}\chi(a)\zeta^-\left(k,\frac aq\right).
\end{equation}
The coefficient matrix is square because $|\mathcal I_q|=\varphi(q)/2$.
For any two characters $\chi,\eta$ of the prescribed parity,
$\chi\overline\eta$ is even. Character orthogonality therefore gives
\[
 \sum_{a\in\mathcal I_q}\chi(a)\overline{\eta(a)}
 =\frac12\sum_{a\in(\Z/q\Z)^\times}\chi(a)\overline{\eta(a)}
 =\begin{cases}
   \varphi(q)/2&\text{if $\chi=\eta$},\\
   0&\text{if $\chi\ne\eta$}.
 \end{cases}
\]
The rows are nonzero and mutually orthogonal, so
\eqref{eq:fourier-atg} gives an invertible linear change of variables
over $\overline{\Q}$. For any finite set of weights these changes
act on separate blocks and together induce a polynomial ring
automorphism over $\overline{\Q}(\pi)$. External input~\ref{in:dir}
applies jointly to all the corresponding primitive indices. Hence
the odd parts are jointly algebraically independent over
$\overline{\Q}(\pi)$ at the fixed denominator $q$.
\end{proof}

\paragraph{A composite modulus.}
At $q=12$ and $k=2$, the two odd characters modulo $12$ are induced
by the quadratic characters $\chi_{-3}$ and $\chi_{-4}$ of conductors
$3$ and $4$. The representatives are $1,5$. The missing Euler
factors are $1+2^{-2}$ and $1+3^{-2}$ respectively, so
\[
 \begin{aligned}
 \zeta^-(2,1/12)-\zeta^-(2,5/12)
   &=12^2(1+2^{-2})L(2,\chi_{-3})=180L(2,\chi_{-3}),\\
 \zeta^-(2,1/12)+\zeta^-(2,5/12)
   &=12^2(1+3^{-2})L(2,\chi_{-4})=160L(2,\chi_{-4}).
 \end{aligned}
\]
Here $\chi_{-3}(5)=-1$ and $\chi_{-4}(5)=1$.
The example shows why the Fourier matrix is taken at modulus $q$
while the independence theorem is applied at the primitive conductors.

\subsection{The even subspace}\label{app:plus}
\begin{lemma}\label{app:cyclo}
For $q\geqslant3$ and $k\geqslant2$, the numbers
$\zeta^+(k,a/q)/(2\pi\ii)^k$, $a\in\mathcal I_q$,
form a $\Q$-basis of the $(-1)^k$-eigenspace of complex conjugation
on $\Q(\ee^{2\pi\ii/q})$.
\end{lemma}
\begin{proof}
We prove the assertion on $V_k^+(q)$ in \cite[(1.2)]{LL} directly.
Differentiate the symmetrically paired partial fractions of
$\pi\cot(\pi x)$ a total of $k-1$ times. The differentiated
series converges absolutely and locally uniformly off $\Z$, so
\[
 \zeta^+\left(k,\frac aq\right)
 =\sum_{m\in\Z}(m+a/q)^{-k}
 =\frac{(-1)^{k-1}}{(k-1)!}
  \left.\left(\frac{d}{dx}\right)^{k-1}\pi\cot(\pi x)\right|_{x=a/q}.
\]
With $z=\ee^{2\pi\ii x}$ we have
$\pi\cot(\pi x)=\pi\ii(z+1)/(z-1)$. Thus
\[
 \frac{\zeta^+(k,a/q)}{(2\pi\ii)^k}
 =\left.\frac{(-1)^{k-1}}{(k-1)!}
   \left(z\frac{d}{dz}\right)^{k-1}\frac{z+1}{2(z-1)}
   \right|_{z=\ee^{2\pi\ii a/q}} .
\]
The expression evaluated here is a rational function over $\Q$.
Consequently, for $u\in(\Z/q\Z)^\times$ the cyclotomic automorphism
sending $\ee^{2\pi\ii/q}$ to $\ee^{2\pi\ii u/q}$ acts on the
normalized values by replacing $a$ with the least positive residue
of $ua$ modulo $q$.

Suppose $\sum_{a\in\mathcal I_q}c_a\zeta^+(k,a/q)=0$ with $c_a\in\Q$.
If the relation is nontrivial, choose $b\in\mathcal I_q$ with
$|c_b|=\max_{a\in\mathcal I_q}|c_a|>0$.
Divide by $(2\pi\ii)^k$, apply the automorphism corresponding to
$b^{-1}$ modulo $q$, and multiply by $(2\pi\ii)^k/q^k$.
Expanding in residue classes gives
\[
 0=\sum_{a\in\mathcal I_q}c_a
 \left(
  \sum_{\substack{n\geqslant1\\bn\equiv a\pmod q}}\frac1{n^k}
  +(-1)^k\!\!\sum_{\substack{n\geqslant1\\bn\equiv-a\pmod q}}\frac1{n^k}
 \right).
\]
The term at $n=1$ is $c_b$. Since the classes $\pm a$ for
$a\in\mathcal I_q$ are all distinct, each $n\geqslant2$ occurs
at most once. Taking absolute values of the tail yields
\[
 |c_b|\leqslant |c_b|\sum_{n\geqslant2}n^{-k}
 \leqslant |c_b|\sum_{n\geqslant2}n^{-2}
 < |c_b|\sum_{n\geqslant2}\frac{1}{n(n-1)}=|c_b|,
\]
a contradiction. Thus the normalized values are linearly independent.
Complex conjugation multiplies each of them by $(-1)^k$.
Since $\Q(\ee^{2\pi\ii/q})$ is quadratic over its maximal real
subfield, each eigenspace has dimension $\varphi(q)/2=|\mathcal I_q|$.
This proves the basis assertion. In particular,
\[
 \dim_\Q V_k^+(q)=\frac{\varphi(q)}2,\qquad
 V_k^+(q)\subset(2\pi\ii)^k\Q(\ee^{2\pi\ii/q})
             \subset\overline{\Q}(\pi).
\]
\end{proof}

\subsection{Proof of the full conjecture}\label{app:proof}
\begin{proof}[Proof of Theorem~\ref{thm:cm}]
Consider a rational linear relation
\[
 c+\sum_k\sum_{a\in(\Z/q\Z)^\times}c_{k,a}\zeta(k,a/q)=0,
\]
where $k$ ranges over any finite set of integers at least two.
Pairing opposite classes by \eqref{eq:opposite} gives
\[
 \begin{aligned}
 0={}&2c+\sum_k\sum_{a\in\mathcal I_q}
     (c_{k,a}+(-1)^k c_{k,-a})\zeta^+(k,a/q)\\
 &\phantom{2c}+\sum_k\sum_{a\in\mathcal I_q}
     (c_{k,a}-(-1)^k c_{k,-a})\zeta^-(k,a/q).
 \end{aligned}
\]
The first line on the right belongs to $\overline{\Q}(\pi)$ by
Lemma~\ref{app:cyclo}. Proposition~\ref{prop:minus} therefore gives
$c_{k,a}-(-1)^k c_{k,-a}=0$ for every $k$ and $a\in\mathcal I_q$.
The remaining relation is
\[
 2c+\sum_k(2\pi\ii)^k
     \sum_{a\in\mathcal I_q}(c_{k,a}+(-1)^k c_{k,-a})
       \frac{\zeta^+(k,a/q)}{(2\pi\ii)^k}=0.
\]
Each inner sum is algebraic by Lemma~\ref{app:cyclo}. Since
$2\pi\ii$ is transcendental and the exponents $k$ are distinct
and positive, $c$ and all the inner sums vanish.
The basis assertion of the same lemma gives
$c_{k,a}+(-1)^k c_{k,-a}=0$ for every pair. Combining the two
equations yields $c_{k,a}=c_{k,-a}=0$.

At each fixed weight, Proposition~\ref{prop:minus} also gives
$V_k^-(q)\cap\overline{\Q}(\pi)=\{0\}$. Each of $V_k^+(q)$
and $V_k^-(q)$ has dimension $\varphi(q)/2$ by the lemma and the
proposition, respectively. Thus
\[
 \boxed{V_k(q)=V_k^+(q)\oplus V_k^-(q),\qquad
 \dim_\Q V_k(q)=\varphi(q).}
\]
\end{proof}

\begin{remark}
For the original assertion at one weight without the constant, a weaker input would
suffice. It is enough that $\pi^k$ and the values $L(k,\psi)$ for primitive $\psi$ of the
prescribed parity and conductor dividing $q$ be linearly independent over $\overline{\Q}$. Equations
\eqref{eq:euler-atg} and \eqref{eq:fourier-atg} transfer this to
$\pi^k$ and the values $\zeta^-(k,a/q)$ for $a\in\mathcal I_q$.
Each $\zeta^+(k,a/q)$ is an algebraic multiple of $\pi^k$, so
independence first forces every odd-part coefficient to vanish.
Lemma~\ref{app:cyclo} then eliminates the even-part coefficients.
\end{remark}

\subsection{Exact dimensions and the counting problem}

\begin{corollary}
With the same external input, for every $q\geqslant3$ and $k\geqslant2$,
\[
 D_k(q)=N_k(q)=\frac{\varphi(q)}2.
\]
If $U\subset\R$ is a $\Q$-vector subspace containing $1$ with
$\dim_\Q U=m<\infty$, then
\begin{align*}
 \bigl|\{a\in\mathcal I_q:\zeta^-(k,a/q)\notin U\}\bigr|
   &\geqslant\max\left(0,\frac{\varphi(q)}2-m+1\right),\\
 \bigl|\{a\in(\Z/q\Z)^\times:\zeta(k,a/q)\notin U\}\bigr|
   &\geqslant\max(0,\varphi(q)-m+1).
\end{align*}
For each of the two bounds there is a subspace $U$ attaining it,
possibly different for the two lists.
\end{corollary}
\begin{proof}
In either list the entries together with $1$ are rationally
linearly independent by Theorem~\ref{thm:cm}. For the list of odd parts
this also follows by expanding the pairs, whose supports are
disjoint. At most $m-1$ entries can lie in $U$. Conversely take
the span of $1$ and as many entries as possible up to $m-1$, and
extend to dimension $m$ if required. Taking $m=1$ gives the assertion
about irrationality. The formula for $D_k(q)$ follows from the
independence with $1$.
\end{proof}

For $q=2$ the original conjecture follows from
$\zeta(k,1/2)=(2^k-1)\zeta(k)>0$. For joint linear independence
with $1$, the conductor-one case of External input~\ref{in:dir}
eliminates all odd weights over $\overline{\Q}(\pi)$. Euler's
formula then leaves a rational relation between $1$ and distinct
positive even powers of $\pi$, which is trivial by transcendence.

\bigskip
\noindent\textbf{Use of AI.}
ChatGPT 6.3 Astra was used extensively to develop and check proofs,
work through the mathematical arguments, review sources and draft
this manuscript.

\bigskip
\begin{flushright}
\begin{minipage}{148mm}
\footnotesize
{\scshape J.\,L.\quad School of Mathematical Sciences,
Key Laboratory of MEA (Ministry of Education) \&
Shanghai Key Laboratory of PMMP, East China Normal University,
Shanghai, China\par}
\smallskip
\textit{E-mail address}\quad
\href{mailto:jialimath001@pku.org.cn}{\nolinkurl{jialimath001@pku.org.cn}}
\end{minipage}
\end{flushright}

\end{document}